\documentclass[11pt,reqno]{amsart}
\usepackage{amssymb,amsmath,amsthm}
\usepackage{mathtools}
\usepackage{tikz}
\usetikzlibrary{arrows.meta}
\usepackage[colorlinks=true,linkcolor=blue,citecolor=blue,urlcolor=blue]{hyperref}
\hypersetup{pdftitle={Wiegand's conjecture on prime spectra of two-dimensional domains of finite type over the integers}}
\calclayout
\allowdisplaybreaks
\newtheorem{thm}{Theorem}[section]
\newtheorem{lem}[thm]{Lemma}
\newtheorem{prop}[thm]{Proposition}
\newtheorem{cor}[thm]{Corollary}
\theoremstyle{definition}
\newtheorem{ex}[thm]{Example}
\newtheorem{examples}[thm]{Examples}
\DeclareMathOperator{\Spec}{Spec}
\DeclareMathOperator{\Max}{Max}
\DeclareMathOperator{\Frac}{Frac}
\DeclareMathOperator{\Ass}{Ass}
\DeclareMathOperator{\htop}{ht}
\DeclareMathOperator{\depth}{depth}
\DeclareMathOperator{\trdeg}{trdeg}
\DeclareMathOperator{\Supp}{Supp}
\DeclareMathOperator{\Ann}{Ann}
\newcommand{\Z}{\mathbb Z}
\newcommand{\Q}{\mathbb Q}
\newcommand{\F}{\mathbb F}
\newcommand{\N}{\mathbb N}
\newcommand{\A}{\mathbb A}
\newcommand{\p}{\mathfrak p}
\newcommand{\m}{\mathfrak m}
\newcommand{\RW}{\textup{(RW)}}
\newtheorem{defn}[thm]{Definition}
\newcommand{\SC}{\textup{(SC)}}
\newcommand{\dd}{\mathrm{d}}
\newcommand{\stage}[1]{\par\smallskip\noindent\emph{#1.}\enspace}
\newcommand{\widebar}[1]{\mkern 1.5mu\overline{\mkern-1.5mu#1\mkern-1.5mu}\mkern 1.5mu}
\begin{document}

\title[Wiegand's conjecture on prime spectra]{Wiegand's conjecture on prime spectra of\\
two-dimensional domains of finite type over $\Z$}

\author[H.~Kim]{Hwankoo Kim}
\address{Department of Computer Engineering, Hoseo University, Asan 31499, Republic of Korea}
\email{hkkim@hoseo.edu}

\dedicatory{Dedicated to Professors Roger and Sylvia Wiegand in appreciation of their inspiring contributions to commutative algebra.}
\date{\today}
\subjclass[2020]{Primary 13A15, 13F20. Secondary 06A07, 12E30, 14G40}
\keywords{Prime spectrum, Wiegand's conjecture, height-one prime,
Hilbert irreducibility, arithmetic surface, prime element}

\begin{abstract}
We prove that the prime spectrum of every two-dimensional domain of
finite type over the integers is order-isomorphic and homeomorphic
to the spectrum of $\Z[X]$. The proof gives a criterion for prescribing
a residue class. Let $A$ be such a domain, $I$ a nonzero ideal and
$a\in A$. Infinitely many distinct height-one primes occur as
$\sqrt{fA}$ with $f\in a+I$ if and only if no height-one prime
contains $I+(a)$. Under this condition the class contains a prime
element precisely when $A_M$ has depth two at every maximal ideal
$M$ containing $I+(a)$. We combine Hilbert irreducibility with two
ways to exclude vertical components. A valuation argument keeps the
direction of the pencil fixed and gives separable closed points of
unbounded degree on the generic curve. For the equations we select,
$P=\sqrt{fA}$ satisfies $fA_P=PA_P$, and the nilradical $P/fA$ is
supported exactly at the common zeros of depth one. Let $H$ be the
largest finite-length submodule of
$\widebar{A}/A$, where $\widebar{A}$ denotes the normalization.
The nilradical is isomorphic to the kernel of multiplication by $f$
on $H$. With this support prescribed, its length can equal the length
of $H$ precisely when every depth-one closed point is a common zero
and $a+I$ meets the annihilator of $H$. We also distinguish weaker
incidence conditions on countable ordered sets.
\end{abstract}
\maketitle

\section{Introduction}\label{intro}

In a two-dimensional domain whose maximal ideals all have height two,
the inclusion order on the spectrum records which closed points lie
on each irreducible curve. In 1986 R.~Wiegand \cite{W86} conjectured
that every two-dimensional domain of finite type over $\Z$ has the
same ordered spectrum as $\Z[X]$. See also \cite[Conjecture 1.7]{Say},
\cite[Conjecture 1.1]{SW05}, \cite[Conjecture 2.12]{WW} and
\cite[Conjecture 2.12]{CEW14}.
Theorem~\ref{wiegand} proves the conjecture. The main step is to
find a curve through prescribed points that meets a given finite
union of curves nowhere else.

\subsection{The incidence problem}
Kaplansky's realization problem asks which partially ordered sets occur
as spectra of Noetherian rings. Even for countable domains, adjoining a
variable can separate rings whose spectra are order-isomorphic.
For example, $\Spec\Z$ and $\Spec\Q[X]$ both consist of a least element
and countably infinitely many incomparable closed points. Yet
$\Spec\Z[Y]$ and $\Spec\Q[X,Y]$ have different orders
\cite{W86}, \cite[Theorem 2.4]{WW}. The distinction can already be detected
by asking how one curve can meet finitely many others. We recall the
relevant condition from \cite[Axioms 2.3]{WW}. For background on the
realization problem see \cite{CEW14, WW}.

Rings are commutative with identity, ring maps preserve the identity, and
domains are nonzero. An affine algebra is of finite type. A finite
algebra is module-finite. An extension of domains $A\subseteq B$ is
birational if it induces an isomorphism of fraction fields. For a
domain $A$, its \emph{normalization} $\widebar{A}$ is the integral
closure of $A$ in $\Frac A$ \cite[Chapter 2]{HS}. An affine curve
over a field is of pure dimension one. A surface has dimension
two. We use the inclusion order on prime spectra. For Noetherian rings
this order determines the topology, since every closed set is a finite
union of closures of points. We write $V_A(I)$ for the primes containing
$I$, $\kappa(P)=\Frac(A/P)$ for the residue field at $P$, and $H_i(A)$
for the primes of height $i$. A prime element is a nonzero nonunit
generating a prime ideal. For an $A$-module $N$, its support
$\Supp_A N$ consists of the primes $P$ with $N_P\ne0$, and
$\Ass_A N$ denotes its set of associated primes. We write
$\Ann_A N=\{a\in A:aN=0\}$ for its annihilator.
For a domain $A$ of dimension at most two, the strict upper set of
$P\in H_1(A)$ is $G_A(P)=\{M\in H_2(A):P\subsetneq M\}$.

\begin{defn}\label{conditions}
Let $A$ be a domain of dimension at most two. Its spectrum satisfies
\RW\ if for every finite set $S\subseteq H_1(A)$ and every finite set
$T\subseteq H_2(A)$ there is a prime $P\in H_1(A)\setminus S$ such that
\[
  T\subseteq G_A(P),\qquad
  G_A(P)\cap\bigcup_{Q\in S}G_A(Q)\subseteq T.
\]
Either set may be empty.
\end{defn}

When all height-one primes have infinite upper sets, the exclusion
$P\notin S$ is automatic, since $T$ is finite. In this case \RW\
is precisely axiom \textup{(P5)} of \cite{WW}. Enlarging $S$ by the
primes already obtained gives infinitely many witnesses
\cite[Remark 2.4(4)--(5)]{SW05}. For instance,
in $\Z[X]$ one may take $S=\{(2)\}$ and $T=\{(2,X)\}$.
The primes $(X-2n)$, $n\in\Z$, all meet the line $V(2)$ in the
single point $(2,X)$.

\subsection{Previous results and contributions}
R.~Wiegand's characterization of $\Spec\Z[X]$ and his results on
affine surfaces over fields \cite{W78}, \cite[Theorem 2]{W86} settle the order question
in positive characteristic for finite type $\Z$-domains of dimension
two. He also treated polynomial rings over orders in number fields
\cite[Theorem 1]{W86}, \cite[Theorem 2.11]{WW}.
Li and S.~Wiegand \cite[Theorem 3.5]{LW} obtained the same order for
affine birational extensions of $\Z[X]$. Saydam treated affine
birational extensions of $D[X]$ for an order $D$ in her dissertation
\cite[Theorem 3.7]{Say}. See also the subsequent paper of Saydam
and S.~Wiegand \cite[Main Theorem 1.2]{SW05}.
Here an order is a subring of a number
field that is finite over $\Z$ and has that field as its fraction
field. The fraction fields in these characteristic-zero cases are
rational function fields over number fields.

For every two-dimensional domain of finite type over $\Z$,
Li and S.~Wiegand \cite[Theorem 2.9]{LW} obtained infinitely many
witnesses when $|T|\le1$, as recalled in \cite[Theorem 3.1]{SW05}.
The convention $S\ne\varnothing$ in \cite{LW} is harmless, since
one may enlarge $S$. A \emph{radical element} in
\cite[Definition 1.8]{LW} and \cite[Definition 2.3]{SW05} is defined
by the order relations alone. In the singleton case one may take a
component of a hypersurface section through the prescribed point,
as in the proof of \cite[Theorem 2.9]{LW}. Several prescribed points
could lie on different components. We construct a single irreducible
curve through all of them and realize its prime ideal as the radical
of a principal ideal.

The generic curve may have positive genus and the surface may have
nonnormal points.
Theorem~\ref{congruence} addresses both issues by prescribing a whole
residue class. If $I\ne0$ and $I+(a)$ lies in no height-one prime,
we construct infinitely many distinct height-one primes $\sqrt{fA}$
with $f\in a+I$. Conversely, a height-one prime containing $I+(a)$
would be the only possible height-one prime radical in the class.

For $A=\Z[X]$ or $A=\F_q[t,X]$, the prime-element conclusion
under the same ideal hypothesis already follows from the polynomial
Schinzel theorem of Bodin, D\`ebes and Najib
\cite[Theorems 1.1 and 1.3]{BDN}. Indeed, choose $0\ne g\in a+I$.
No height-one divisor of $g$ contains $I$, so prime avoidance gives
$0\ne h\in I$ relatively prime to $g$. Their results applied to
$g+hY$ give irreducible values $g+hM$ for polynomials $M$ of
arbitrarily large degree in $X$. These values are prime in the
two UFDs, and unbounded degree gives infinitely many distinct prime
ideals. For related specialization results see
\cite[Theorem 1.1]{BDKN} and \cite[Theorem 1.7 and Remark 1.8]{BDK}.

The order problem uses just the radical statement. When $I+(a)$
is contained in no height-one prime, the class contains a prime
element precisely when every point of $V_A(I+(a))$ has depth two. For the selected equations, $P/fA$ with
$P=\sqrt{fA}$ is supported exactly at the common zeros of depth one.
We identify this module with the kernel of multiplication by $f$ on
$\widebar{A}/A$. Although the latter quotient can be supported on
a curve, only its largest finite-length submodule contributes to this
kernel. Among nonzero equations $f$ for which $P=\sqrt{fA}$ is a
height-one prime and $fA_P=PA_P$, the length of that submodule is
the best uniform bound on $\ell_A(P/fA)$ as the residue class varies.

For a fixed residue class, Corollary~\ref{arithdegree} determines all
the kernels that occur with the specified support. Write $H_A$ for
the finite-length submodule just described. The full bound is attained
precisely when every depth-one closed point is a common zero and
$a+I$ meets $\Ann_A H_A$. The second condition detects information
that the set of common zeros alone cannot record. In
Examples~\ref{depth}\textup{(d)} two classes modulo the same ideal
have the same unique common zero and give lengths one and two.

Charles's arithmetic Bertini theorem \cite[Theorem 1.6]{Charles}
concerns the density of sections with irreducible divisor in growing
powers of an ample Hermitian line bundle on a projective arithmetic
variety. His Corollary~3.5 also allows prescribed restrictions on a
finite subscheme and excludes sections vanishing identically on any
component of a given positive-dimensional subscheme. In particular,
for a characteristic-zero affine surface with $A/I$ finite as a set,
one can apply this result on a projective closure. Equip
$\mathcal O(1)$ with an ample metric by \cite[Corollary 2.9]{Charles},
use the affine chart to trivialize it, and prescribe the image of $a$
on the finite subscheme $\Spec(A/I)$. Require the divisor to contain
no curve component of the boundary. Its restriction to the generic
projective curve has positive degree, so the irreducible divisor is
horizontal and meets the affine chart. Its multiplicity is one by
\cite[Remark 1.2]{Charles}. Thus the section on the affine chart
has a prime radical and is reduced at its generic zero.

In the general affine problem the coset $a+I$ fixes the entire restriction to $\Spec(A/I)$,
which may itself be a curve. This constraint is what makes it possible
to control every intersection with a finite union of curves.

The use of a pencil and Hilbert irreducibility in this incidence
problem goes back to the polynomial case. See
\cite[proof of Theorem 2.10]{WW} and
\cite[proofs of Theorems 2.8 and 3.5]{LW}. For a related perturbation
of a regular sequence over an algebraically closed field see
\cite[Lemma 4]{W78}, \cite[Theorem 2.9]{WW}.
Here we apply Hilbert irreducibility on the generic curve of the
given surface to obtain a single separable closed point. This leaves
a separate problem on the
surface. Every member of a pencil $g+ch$ can contain a vertical
component, even if $g$ and $h$ have no common divisor of height one.
Examples~\ref{small} exhibit this obstruction on generic curves of
genus zero and one. In the genus-one example, changing the pencil
produces an explicit family of principal primes of generic degree five.
A characteristic-two example separates the effect of a pole on each
component from that of a nonzero differential on the generic curve.

Lemma~\ref{pencil} gives two ways to exclude vertical components.
For the general problem of finding a hypersurface containing a given
subscheme and avoiding positive-dimensional components in every fiber,
see Gabber, Liu and Lorenzini \cite[Theorem 5.1]{GLL}. Here we also
keep the prescribed residue class while varying the parameter.
The first construction counts the components of each fiber, treats small residue
fields separately and restricts $c$ to an arithmetic progression.
The second keeps $h$ fixed and replaces $g$ by $g+hz$. We choose
$z$ so that the new ratio has a pole at some place of the function
field of each vertical component on which $h$ is nonzero. One choice works
simultaneously for all components and all parameters. The pole on the
generic curve also gives a lower bound for the degree of the map to
the line. An alternative proof compares degrees of pole divisors
on normal projective curves. For the length formula we give both
a proof by intersection in the normalization and a proof using the
exact sequence of the normalization quotient.

Section~\ref{arith} develops the construction and proves the
conjecture. Corollary~\ref{arithdegree} gives generic closed points of
arbitrarily large degree. Corollaries~\ref{twoequations}
and~\ref{hyp} treat intersections of two curves and prime lifting
on a hypersurface. Section~\ref{posets} examines how much of \RW\
is needed at the level of ordered sets. In particular, testing
prescribed sets of any fixed bounded size is insufficient.

\section{Prime radicals and the arithmetic spectrum}\label{arith}

We first specialize a pencil on an affine curve and then construct
pencils on the surface for which no extra component occurs in a
closed fiber. The two constructions in Lemma~\ref{pencil} use,
respectively, the finiteness statements of Lemma~\ref{badfib} and
valuations of one-variable function fields. Theorem~\ref{congruence}
passes from the generic curve to a prime radical and measures the
remaining nilradical by means of the normalization. We then apply
the prime-radical assertion to prove the order characterization
and use the length calculation to distinguish principal witnesses.
For the order isomorphism alone, the congruence proof of
Lemma~\ref{pencil}\textup{(i)} and Steps~1--2 of
Theorem~\ref{congruence} suffice for the construction.

\subsection{Specialization on an affine curve}\label{pencils}
Both constructions require parameters in the base ring. The first
also prescribes a progression. We record the version of Hilbert
irreducibility that allows these choices.

\begin{defn}\label{ihi}
A domain $D$ with fraction field $K$ satisfies \emph{integral Hilbert
irreducibility} if, for every irreducible $F(U,Y)\in K(U)[Y]$ of
positive degree and separable in $Y$, infinitely many $c\in D$ give
a well-defined irreducible $F(c,Y)\in K[Y]$ of the same $Y$-degree.
\end{defn}

Here the integrality condition concerns the parameter $c\in D$.
Irreducibility is tested in $K[Y]$. The integrally Hilbertian condition of
\cite[Definitions 1.2 and 2.11]{BDK} also controls fixed divisors.

The two base rings used below satisfy Definition~\ref{ihi}.
For $D=\Z$, pass to the monic associate of $F$ over $\Q(U)$.
Outside a thin set of rational parameters the monic associate is
defined and remains irreducible \cite[Proposition 3.3.5]{Serre}.
By S.~D.~Cohen's estimate \cite[Theorem 3.4.4]{Serre}, the thin set contains
$O(\sqrt{N}\log N)$ integers of absolute value at most $N$.
Discarding also the finitely many poles of the coefficients and
zeros and poles of the scaling factor leaves infinitely many integers.
For $D=\F_q[t]$, with $\F_q$ a finite field, clear the denominators
in $K[U]$ and divide out the content in that ring. The resulting
primitive polynomial in $K[U,Y]$ is irreducible by Gauss's lemma.
By \cite[Theorem 1.1]{BE}, the proportion of monic polynomials of
degree $n$ in $\F_q[t]$ giving an irreducible specialization tends to
one as $n$ grows. Excluding the zeros of the leading coefficient
and the zeros and poles of the scaling factor removes only finitely
many parameters.

For any $D$ satisfying Definition~\ref{ihi}, the change of variable
$U\mapsto c_0+dU$ for $c_0,d\in D$, $d\ne0$, is an automorphism of
$K(U)$ over $K$. Applying the definition to the transformed polynomial
gives infinitely many specializations in $c_0+dD$. Any finite set of
parameters can still be omitted.

We need the entire zero scheme of a section to be a single reduced
point. The following argument also covers pencils of sections of a
nontrivial line bundle.

\begin{lem}\label{curve}
Let $D$ be a domain satisfying integral Hilbert irreducibility and put
$K=\Frac D$. Let $X$ be an integral affine curve of finite type over
$K$. Let $s,h$ be global sections of an invertible sheaf on $X$ having
no common zero, with $h\ne0$. Suppose $u=-s/h$ is transcendental over
$K$ and $K(X)/K(u)$ is finite separable. For $c_0,d\in D$ with
$d\ne0$, there are infinitely many $c\in c_0+dD$ for which the zero
scheme of $s+ch$ is a single reduced closed point with residue field
finite separable of degree $[K(X):K(u)]$ over $K$. Distinct such
parameters give distinct points.
\end{lem}

\begin{proof}
\stage{Step 1. Pass to the chart where the quotient is defined}
Since $s,h$ have no common zero, they generate the invertible sheaf
and define a morphism $[-s:h]:X\to\mathbb P^1_K$. The inverse image
$X_h$ of the standard chart with second coordinate nonzero is affine.
Indeed, the graph is closed since $\mathbb P^1_K$ is separated
\cite[Tag 01KS]{Stacks}. Its intersection with $X\times_K\A^1_K$
identifies $X_h$ with a closed subscheme of an affine scheme of finite
type over $K$. Thus $X_h=\Spec E$ for a finitely generated $K$-domain
$E$. This open set is nonempty, so $\Frac E=K(X)$. On this chart $h$
trivializes the sheaf and $s+ch=h(c-u)$. Outside the chart $s$ is
nonvanishing wherever $h$ vanishes. Thus the entire zero scheme is
$\Spec(E/(u-c)E)$.

\stage{Step 2. Give a presentation over an open subset of the line}
Transcendence gives an injection $K[u]\hookrightarrow E$.
Localizing at its nonzero polynomials gives a $K(u)$-subalgebra of
the finite extension $K(X)$. It is a finite-dimensional domain over
a field and hence a field. Since it contains $E$, it equals $K(X)$.

Take a primitive element $\alpha$ of $K(X)/K(u)$ with monic minimal
polynomial $F(u,Y)$ \cite[Chapter V]{LangAlg}. The preceding
localization equality puts $\alpha$ in $E_b$ for some nonzero
$b\in K[u]$. Enlarge $b$ by multiplication so that the coefficients
of $F$ belong to $K[u,1/b]$ and its nonzero discriminant is a unit
there. Express finitely many $K$-algebra generators of $E$ in the
power basis of $\alpha$ over $K(u)$ and include their coefficient
denominators in $b$ as well. Now every such generator belongs to
$K[u,1/b][\alpha]$, while $\alpha$ itself belongs to $E_b$.
This gives the equality in the presentation
\[
                E_b=K[u,1/b][\alpha]
                   \simeq K[u,1/b][Y]/(F(u,Y)).
\]
For the kernel, division by the monic polynomial leaves a remainder
of degree less than $[K(X):K(u)]$. Linear independence of the power
basis over $K(u)$ forces every coefficient of a vanishing remainder
to be zero.

\stage{Step 3. Specialize without losing any part of the fiber}
By Definition~\ref{ihi} and the change of variable above, infinitely
many $c\in c_0+dD$ preserve the irreducibility and degree of $F$.
Exclude the finitely many zeros of $b$. In $E/(u-c)E$ the element
$b(u)$ is already
the unit $b(c)$. Therefore
\[
 E/(u-c)E \ \simeq\ E_b/(u-c)E_b\ \simeq\ K[Y]/(F(c,Y)).
\]
This field has the asserted degree and is separable by the discriminant
condition. Finally $u-c$ and $u-c'$ generate the unit ideal in $E$
for $c\ne c'$, so the corresponding nonempty fibers are disjoint.
\end{proof}

The denominator in Step~2 matters even in degree one. Take
$X=\Spec K[z,z^{-1}]$, $s=-z$ and $h=1$. For $\alpha=u=z$ the
minimal polynomial $Y-u$ specializes at $0$ to $Y$, which is
irreducible. Yet the fiber there is empty. The generator $z^{-1}$
forces us to invert $u$ in the presentation, excluding this value.

\subsection{Vertical divisors of a pencil}
Let $A$ be a two-dimensional domain of finite type over $\Z$, and
put $L=\Frac A$. We specify a one-dimensional subring over which the
generic fiber is an affine curve, keeping track of separability in
positive characteristic.

\smallskip
\noindent\emph{Heights and residue fields.}
Let $D_0$ be the prime subring of $A$, either $\Z$ or $\F_p$.
The ring $A$ is Noetherian and Jacobson. Every maximal ideal contracts
to a maximal ideal of $D_0$ and has finite residue field
\cite[Tags 00GB and 00GC]{Stacks}. Since $D_0$ is universally
catenary, the dimension formula gives, for each $M\in\Max A$,
\[
 \htop M=\htop(M\cap D_0)+\trdeg_{\Frac D_0}L
   =\begin{cases}
        1+\trdeg_{\Q}L&\text{in characteristic zero},\\
        \trdeg_{\F_p}L&\text{in characteristic }p.
     \end{cases}
\]
Here the residue transcendence degree is zero
Here the residue transcendence degree is zero, and $D_0$ is
Cohen--Macaulay \cite[Tags 00NM and 02IJ]{Stacks}. The right side
is independent of $M$, so it equals $\dim A=2$. In particular every
height-one prime $Q$ is nonmaximal and $\dim A/Q=1$.

\smallskip
\noindent\emph{Choice of base.}
In characteristic zero set $D=\Z$. In characteristic $p$ choose
$t\in A$ with $\dd t\ne0$ in $\Omega_{L/\F_p}$ and set $D=\F_p[t]$.
Indeed $L$ is finitely generated of transcendence degree two over the
perfect field $\F_p$. A separating transcendence basis shows that
$\dim_L\Omega_{L/\F_p}=2$ \cite[proof of Tag 031W]{Stacks}.
The differentials of algebra generators of $A$ span this space, so
such a $t$ exists. It is transcendental because every element algebraic
over $\F_p$ is separable over $\F_p$ and has zero differential.

We call these choices of $D$ \emph{admissible} for $A$ and put
$K=\Frac D$, $A_K=A\otimes_D K$. Both choices satisfy
Definition~\ref{ihi}. In either case $A$ is of finite type
over $D$ and $\trdeg_K L=1$. Thus $\Spec A_K$ is an integral affine
curve. A height-one prime of $A$ is \emph{horizontal} over $D$ if it
contracts to zero and \emph{vertical} otherwise. We call a height-one
prime containing $f$ a divisor of $f$, with no multiplicity intended.
Localization at $D\setminus\{0\}$ preserves all chains below a
horizontal prime. Hence the horizontal height-one primes correspond
bijectively to the closed points of $\Spec A_K$. For a nonzero
prime $\p$ of $D$, the height-one primes over $\p$ are precisely
the minimal primes of $\p A$ when $\p A\ne A$. Indeed $\p$ is
principal, and its generator is nonzero in $A$, so the principal
ideal theorem applies. For each such $Q$ the ring $A/Q$ is a
one-dimensional affine domain over $\kappa(\p)=D/\p$, whence
$\trdeg_{\kappa(\p)}\Frac(A/Q)=1$.

In particular, when $D=\Z$, a vertical divisor is a component of
the fiber over a rational prime $p$. To exclude these divisors one
must test all minimal primes of $pA$. The fiber may be reducible or
nonreduced, and it is empty if $p$ is a unit in $A$.

\smallskip
\noindent\emph{A separability test.}
In characteristic zero $\dim_L\Omega_{L/K}=1$ by separability.
In characteristic $p$ the transitivity sequence gives
$\Omega_{L/K}\simeq\Omega_{L/\F_p}/L\,\dd t$, also of dimension one.
Here the image of $L\otimes_K\Omega_{K/\F_p}$ is exactly the line
spanned by $\dd t$. For either base, if $\dd u\ne0$ in $\Omega_{L/K}$,
transitivity gives $\Omega_{L/K(u)}=\Omega_{L/K}/L\,\dd u=0$.
Since $L/K(u)$ is finitely generated, it is finite separable
\cite[Tags 00RS and 090W]{Stacks}. Comparing transcendence degrees
now shows that $u$ is transcendental over $K$. This deduction avoids
any assumption of perfection for $\F_p(t)$.

The condition $\dd t\ne0$ cannot be omitted from this choice of base.
Indeed, take $A=\F_p[x,y]$ and $t=x^p$. For $K=\F_p(t)$ every field
quotient of $A_K$ contains a $p$th root of $t\notin K^p$, so no such
quotient is a finite separable extension of $K$.

The first part of the next lemma bounds how many residues a given
fiber can exclude. The second shows that only finitely many fibers
impose any restriction.

\begin{lem}\label{badfib}
Let $A$ be a two-dimensional domain of finite type over $\Z$, let
$D$ be admissible for $A$, and set $K=\Frac D$.
\begin{enumerate}
\item There is an integer $b\ge1$ such that at most $b$ height-one
primes of $A$ lie over each nonzero prime of $D$.
\item Let $g,h\in A$ be nonzero with no common height-one divisor,
and suppose $u=-g/h$ is transcendental over $K$. Only finitely
many vertical height-one primes of $A$ contain $g+ch$ for at least
one $c\in D$. In particular their contractions form a finite set of
nonzero primes of $D$.
\end{enumerate}
\end{lem}

\begin{proof}
\stage{Part (1). A uniform bound for the components}
By Noether normalization on $A_K$ \cite[Tag 00OY]{Stacks}, there
exists $z\in A_K$ transcendental over $K$ such that $A_K$ is finite
over $K[z]$. Multiplying $z$ by a nonzero element of $D$ does not
change $K[z]$, so we can take $z\in A$. Each of finitely many
$D$-algebra generators of $A$ satisfies a monic equation over $K[z]$.
Inverting a common nonzero denominator $d\in D$ makes the coefficients
belong to $C=D[1/d][z]$. Thus $A[1/d]$ is finite over $C$, say with
$s$ module generators.

Fix $0\ne\p\in\Spec D$ with $d\notin\p$. If $Q$ is a height-one
prime over $\p$, then $QA[1/d]\cap C=\p C$. In fact, a strictly
larger contraction would give a nonzero polynomial over $\kappa(\p)$
annihilating the image $\bar z$ of $z$ in $A/Q$. Finiteness over $C$
would then make $\Frac(A/Q)$ algebraic over $\kappa(\p)$, contrary to
its transcendence degree one. In particular $\bar z$ is transcendental
for every such $Q$.

The distinct primes $Q$ over $\p$ of height one therefore give distinct
primes of the fiber algebra
\[
        A[1/d]\otimes_C\Frac(C/\p C)
                = A[1/d]\otimes_C\kappa(\p)(z).
\]
Its vector-space dimension over $\kappa(\p)(z)$ is at most $s$.
Every prime of this finite-dimensional algebra is maximal, and a
list of distinct maximal ideals gives a surjection onto the product
of their residue fields by the Chinese remainder theorem. This bounds
the length of the list by $s$. For the finitely many $\p$ containing
$d$, every height-one prime above $\p$ is minimal over the nonzero
ideal $\p A$. Taking the maximum of $s$ and these finitely many counts
gives the desired bound.

\stage{Part (2). Finiteness of the vertical divisors of the pencil}
Put $R=A[1/h]$. Since $u=-g/h$ is transcendental over $K$ and
$\trdeg_K\Frac A=1$, $\Frac R$ is finitely generated and
algebraic over $K(u)$, hence finite over it. The ring $R$ is of
finite type over $D$, hence over $D[u]$. Inverting a common nonzero
denominator $w\in D[u]$ for the coefficients of monic equations
over $K(u)$ for its generators makes $R_w$ finite over $D[u]_w$
\cite[Tag 02JJ]{Stacks}. Here $D[u]$ is a polynomial subring of
$R$ by transcendence. In particular $w$ is nonzero in $R$, and
the choice of $w$ depends only on the pencil, independently of $c$.

Let $Q$ be a vertical height-one prime over $\p$ containing $g+ch$
for some $c\in D$. Then $h\notin Q$, since otherwise $g\in Q$ as
well. Thus $QR$ has height one. Its contraction to $D[u]$ contains
$(\p,u-c)$ and hence equals this maximal ideal, whose residue field
is $\kappa(\p)$.

Suppose $w\notin QR$. Write $w=w_0/h^j$ with $w_0\in A$ and $j\ge0$.
Finiteness after inverting $w$ would make
\[
    R_w/QR_w \simeq (A/Q)[1/\bar h,1/\bar w_0]
\]
finite over $\kappa(\p)$. Both denominators are nonzero in $A/Q$.
The fraction field of this localization is therefore $\Frac(A/Q)$,
of transcendence degree one over $\kappa(\p)$, a contradiction.
It follows that $QR$ is minimal over $wR$ since it has height one
and $w\ne0$. The Noetherian ring $R$ has only finitely many such
primes. Their contractions to $A$ include every possible $Q$,
independently of the parameter.
\end{proof}

For $A=D[Y]$ the vertical height-one primes are $\p D[Y]$.
Excluding them amounts to making the specialized polynomial primitive.
Compare the Hilbert--Schinzel specialization theorem
\cite[Theorem 1.1]{BDKN} for polynomial rings. On a general surface
several components of a single fiber can exclude different residues.
The following examples show how this can happen even when the
two generators have no common divisor of height one. In the second
example we compute the prime ideals obtained after changing the
first generator. In the third we keep the second generator fixed
and vary the degree of the resulting separable map.

\begin{examples}\label{small}
\textup{(a)} \emph{Two components over $2$.}
In the domain $A=\Z[x,y]/(xy-2)$, take $g=x$ and $h=-(x+y)$.
Here $xy-2$ is irreducible by Gauss's lemma over $\Z[x]$.
A common height-one divisor would contain the height-two maximal ideal
$(x,y)$, whose residue field is $\F_2$.
Nevertheless $g+ch$ belongs to $(2,x)$ for every even $c$, and to
$(2,y)$ for every odd $c$. These are the two components over $2$.
Changing $g$ to $g+(x+1)(x+y)$ preserves its class modulo $(x+y)$
and gives the nonzero residues $y$ and $x^2$ on the two components.
Now $c\equiv0\bmod 2$ avoids both.

\smallskip
\noindent\textup{(b)} \emph{A genus-one curve and a multiple component.}
Let $A=\Z[x,y]/(x^2y(x+y)-2)$, $I=(x+y)A$ and $a=x$. Over $\Q$,
$x$ is invertible. The substitution $v=x(x+2y)$ gives
\[
 A_{\Q}\simeq\Q[x,x^{-1},v]/(v^2-x^4-8),
 \qquad y=(v-x^2)/(2x).
\]
The quartic $x^4+8$ has four simple roots, so it is not a square in
$\widebar{\Q}(x)$. Thus the generic curve is geometrically integral.
The original equation is primitive over $\Z$, so Gauss's lemma gives
a domain $A$, and the dimension formula gives $\dim A=2$. The degree-two
map to the $x$-line on the smooth projective model is branched at the
four roots. At infinity, $t=1/x$ and $w=v/x^2$ give $w^2=1+8t^4$,
with two unramified points at $t=0$. Riemann--Hurwitz therefore gives
$2g-2=2(-2)+4=0$ \cite[Tag 0C1B]{Stacks}.

The only common zero of $x$ and $x+y$ is $M=(2,x,y)$, since
$A/(x,y)\simeq\F_2$. In fact $A_M$ is regular since $M=(x,y)$
has height two. The ratio $x/(x+y)$ is nonconstant on the geometric
generic curve. Otherwise $y/x$ would be constant and $x^2y(x+y)=2$
would make $x$ algebraic over $\Q$. The ratio is therefore separating
in characteristic zero. In the fiber over $2$ the lines $x=0$,
$y=0$ and $x+y=0$ meet at $M$, and the first has multiplicity two.
Every member $x-c(x+y)$ with $c\in\Z$ vanishes on the first line
for even $c$ or on the second for odd $c$.

Replace $x$ by $x+(x+1)(x+y)$ and retain the direction $-(x+y)$.
For even $c$ the restrictions of $f_c=x+(x+1-c)(x+y)$ to the
three reduced lines are $y$, $x^2$ and $x$, respectively. In fact
$f_cA$ is prime for every even $c$. To see this, set $d=x+1-c$
in $A/f_cA$. Since $x=-d(x+y)$, the element $d$ divides $x$,
hence divides both $2=x^2y(x+y)$ and $1-c=d-x$. These integers are
coprime, so $d$ is a unit. Now $x+y=-x/d$ and $y=-x(x+2-c)/d$.
Eliminating $y$ gives
\[
 A/f_cA\simeq
 \left(\Z[X]/\bigl(X^4(X+2-c)-2(X+1-c)^2\bigr)\right)
 [1/(X+1-c)] .
\]
The inverse substitution is valid since $X+1-c$ is inverted.
The monic quintic is Eisenstein at $2$, as $1-c$ is odd.
The linear polynomial $X+1-c$ has nonzero class in the resulting
domain. Thus the localization is a domain with generic field of degree
five over $\Q$. For $c\ne c'$ the difference $f_c-f_{c'}=(c'-c)(x+y)$
is a unit on the generic curve. The corresponding primes are therefore
distinct, and each chosen generator $f_c$ belongs to $a+I$.

\smallskip
\noindent\textup{(c)} \emph{A multiple fiber and an inseparable ratio.}
Let $A=\F_2[x,y]$, $t=x^2y$, $D=\F_2[t]$ and $K=\F_2(t)$.
The base is admissible since $\dd t=x^2\dd y\ne0$ over $\F_2$.
Take $g=x^2$ and $h=(x+y)^2$. They have no common height-one divisor.
The fiber over $t=0$ has the component $x=0$ with multiplicity two
and the component $y=0$ with multiplicity one. On the reduced lines
the restrictions of $g+ch$ are $c(0)y^2$ and $(1+c(0))x^2$.
Thus every $c\in D$ gives a vertical divisor. Furthermore,
$\Frac A=K(x)$ since $y=t/x^2$, and $u=-g/h=x^6/(x^6+t^2)$ is a
square in this field.

Fix any even integer $N\ge2$. Put $z=x+x^N+y^N$, $G=g+hz$ and
$U=-G/h=u-z$. On $x=0$ and $y=0$ the respective restrictions of
$U$ as rational functions are $y^N$ and $1+x+x^N$. At any other
closed fiber over $\p$, let $a\in k=\kappa(\p)$ be the nonzero
image of $t$. Its coordinate ring is $k[x,x^{-1}]$, since $x^2y=a$.
On this fiber
\[
        U=\frac{x^6}{x^6+a^2}+x+x^N+\frac{a^N}{x^{2N}} .
\]
The first term is regular at infinity and the displayed function
has a pole of order $N$ there. On each component $h$ is nonzero
at the generic point and $U$ is nonconstant. Consequently no
$G+ch=h(c-U)$ has a vertical divisor.

The same expression with $a=t$ holds on the generic curve.
There $\dd U=\dd x\ne0$ over $K$. With denominator
$x^{2N}(x^6+t^2)$ the numerator is
$x^{2N+6}+(x^{2N+1}+x^{3N}+t^N)(x^6+t^2)$.
It has degree $3N+6$ and constant term $t^{N+2}$, and its residue
modulo $x^6+t^2$ is $x^{2N+6}$, a unit modulo that polynomial.
Thus the fraction is reduced. Its pole divisor on $\mathbb P^1_K$
has degree $2N+6+N$, counting the finite poles and infinity.
It follows that $[K(x):K(U)]=3N+6$
\cite[Tags 0AYY and 0AYZ]{Stacks}, and the extension is separable.

Omitting $x$ from $z$ preserves the nonconstant restrictions on
all components but makes the new ratio $U'$ a square in $K(x)$.
It still has a pole of order $N$ at infinity, so it is transcendental
over $K$. Its order at zero on the $U'$-line is one, hence it is
not a square in $K(U')$. Thus $K(x)/K(U')$ is inseparable.
If instead we omit $y^N$ from the original $z$, the differential
remains $\dd x$ but $G+ch$ vanishes
on $x=0$ whenever $c(0)=0$.
\end{examples}

\subsection{Two constructions of a pencil}
Part~\textup{(i)} of the next lemma supplies the pencil needed for
the congruence theorem. We first prove it by imposing congruences
on the parameter. Part~\textup{(ii)} gives a second proof with no
restriction on the parameter and with control of the generic degree.

\begin{lem}\label{pencil}
Let $A$ be a two-dimensional domain of finite type over $\Z$, let
$D$ be admissible for $A$, and put $K=\Frac D$ and $L=\Frac A$.
\begin{enumerate}
\item[\textup{(i)}] Let $0\ne I\subseteq A$ be an ideal and $a\in A$ such that no
height-one prime contains $I+(a)$. Let $E$ be a finite set of maximal
ideals outside $V_A(I+(a))$. There exist nonzero $g\in a+I$ and
$0\ne h\in I$ with no common height-one divisor and with
$\dd(-g/h)\ne0$ over $K$, and a progression $c_0+dD$ with $c_0,d\in D$,
$d\ne0$, such that for every $c$ in this progression, $g+ch$
belongs to no member of $E$ and has no vertical divisor.
\item[\textup{(ii)}] Fix any nonzero $g,h\in A$ with no common
height-one divisor and an integer $m\ge1$. There exists $z\in A$
such that, for $G=g+hz$ and $U=-G/h$, the element $G+ch$ has no
vertical divisor for \emph{every} $c\in D$. Moreover, $U$ is
transcendental over $K$ and $L/K(U)$ is finite separable of degree
greater than $m$.
\end{enumerate}
\end{lem}

\begin{proof}[Proof of \textup{(i)} by congruences]
\stage{Step 1. Residues at the prescribed points}
If $M\in E$ contains $I$, every element of $a+I$ avoids $M$.
For the remaining $M\in E$, the ideals $M$ and $I$ are comaximal.
These remaining maximal ideals are pairwise comaximal. The Chinese
remainder theorem gives $g_0\equiv a\bmod I$ with residue $1$ at each
of them. Put $J=I\prod_{M\in E}M$, with the empty product understood
as $A$. It is nonzero since $A$ is a domain and each factor is nonzero.
Thus $g_0+J\subseteq a+I$, and every element of $g_0+J$ avoids $E$.
For every height-one prime $Q$ we have
\[
                J\subseteq Q\quad\Longleftrightarrow\quad I\subseteq Q ,
\]
since no maximal ideal of height two is contained in $Q$.

\stage{Step 2. Components with small residue fields}
Take $b$ from Lemma~\ref{badfib}(1) and let $\mathcal Q$ consist
of all vertical height-one primes over $\p$ with $|\kappa(\p)|\le b$.
There are only finitely many such $\p$ for either choice of $D$,
so $\mathcal Q$ is finite. For $Q\in\mathcal Q$ containing $g_0$, we have
$I\not\subseteq Q$, since otherwise $Q$ would contain $I+(a)$.
By Step 1 we have $J\not\subseteq Q$ as well. Distinct height-one
primes are incomparable. Primality of $Q$ therefore lets us choose
\[
      w_Q\in J\prod_{\substack{Q'\in\mathcal Q\\Q'\ne Q}}Q'
                          \ \setminus\ Q .
\]
Let $g=g_0+\sum_{Q\in\mathcal Q,\,g_0\in Q}w_Q$.
For any $Q\in\mathcal Q$, all terms $w_{Q'}$ with $Q'\ne Q$
vanish modulo $Q$. The image of $g$ modulo $Q$ is therefore the
image of $w_Q$ if $g_0\in Q$, and that of $g_0$ otherwise.
In either case it is nonzero. Thus
$g\in g_0+J$ avoids all of $\mathcal Q$. If $\mathcal Q$ is empty
and $g_0=0$, take any nonzero $g\in J$ instead. This construction
does not require distinct components of a fiber to be comaximal.

\stage{Step 3. A separating ratio}
The height-one divisors of $g$ are minimal over $gA$, so there are
finitely many. None contains $J$, since such a divisor would contain
$I$ by Step 1 and then $a$ because $g\in a+I$. By finite prime
avoidance \cite[Tag 00DS]{Stacks} choose $0\ne h\in J$ outside their
union. If $g$ is a unit, any nonzero $h\in J$ will do. Put $u=-g/h$.
If $\dd u=0$ over $K$, choose $x=1$ when $\dd g\ne0$ and otherwise
choose $x\in A$ with $\dd x\ne0$. This last choice exists because
the differentials of elements of $A$ span $\Omega_{L/K}$ for
$L=\Frac A$. Then $\dd(gx)\ne0$, so $1+gx\ne0$. Replace $h$ by
$h(1+gx)$. The multiplier is $1$ modulo each divisor of $g$,
so no common divisor is introduced and $h(1+gx)\in J$. The new
ratio has differential $\dd(u/(1+gx))=-u\,\dd(gx)/(1+gx)^2\ne0$.
In what follows $h$ denotes the resulting element.

\stage{Step 4. The progression}
The final ratio $-g/h$ is transcendental over $K$ by the
separability test. We now fix $g,h$. By Lemma~\ref{badfib}(2)
the contractions of all vertical divisors of the members $g+ch$,
as $c$ ranges over $D$, form a finite exceptional list. The list
is formed after the adjustment in Step~3, since that adjustment
may change it. The bound $b$ and the set $\mathcal Q$ in Step~2
depend only on $A$ and $D$.
For each $\p$ on the finite exceptional list with $|\kappa(\p)|\le b$
impose $c\equiv0\bmod\p$. At every vertical height-one prime above
such a $\p$, the residue of $g+ch$ then equals that of $g$, which
is nonzero by Step 2.

For each remaining $\p$ on the list, consider all vertical
height-one primes $Q$ over $\p$. If there are none, every residue
is allowed. If $h\in Q$, then $g\notin Q$ and $Q$ excludes no residue.
If $h\notin Q$ and $g+ch,g+c'h\in Q$, then
$(c-c')h\in Q$, so $c-c'\in Q\cap D=\p$. Thus $Q$ excludes at
most one residue. By Lemma~\ref{badfib}(1) at most $b$ residues
are excluded in total, whereas $|\kappa(\p)|>b$. Choose any allowed
residue.

The Chinese remainder theorem in $D$ gives a simultaneous solution
$c_0$. Since $D$ is a principal ideal domain, the solutions form
$c_0+dD$ with $d$ generating the product of the primes on the list
and $d=1$ for an empty list. Outside this list no vertical divisor
can occur for any parameter. Finally $g+ch\in g_0+J$ for every
$c\in D$, so the congruence and all conditions at $E$ are preserved.
\end{proof}

\begin{proof}[Proof of \textup{(ii)} by valuations]
We use the same polynomial relations on the generic curve and on all
the vertical components. The valuations may vary with the component.
The exponents in the construction of $z$ will be independent of it.

\stage{Step 1. A uniform comparison of orders}
Choose a finite list $x_1,\ldots,x_s$ of $D$-algebra generators of
$A$ that includes $g$ and $h$. For every ordered pair $i\ne j$ choose
a nonzero polynomial $F_{ij}\in D[X,Y]$ with $F_{ij}(x_i,x_j)=0$.
Indeed, $\trdeg_K L=1$ gives a relation over $K$, and we may clear
denominators. Divide out the gcd of its coefficients. The relation
persists since $A$ is a domain. Since $D$ is a PID, the resulting
polynomial has nonzero reduction modulo every nonzero prime of $D$.
Fix $C\ge1$ bounding the $X$-degrees of all the $F_{ij}$.

Consider either $(F,k)=(L,K)$ or
$(F,k)=(\Frac(A/Q),\kappa(\p))$ for a vertical height-one prime $Q$
over $\p$. Write $\xi_j$ for the image of $x_j$ in $F$. In both
cases $F=k(\xi_1,\ldots,\xi_s)$ has transcendence degree one over
$k$, so some $\xi_l$ is transcendental. Take a normalized discrete
valuation $v$ of $F$ above the place at infinity of $k(\xi_l)$.
Indeed $F/k(\xi_l)$ is finite, and localizing the integral closure
of $k[1/\xi_l]_{(1/\xi_l)}$ in $F$ at a prime over its maximal
ideal gives a discrete valuation ring \cite[Tag 09IG]{Stacks}.
Thus $v$ is trivial on $k^\times$, $v(\xi_l)<0$ and $v(F^\times)=\Z$.
We put $v(0)=+\infty$.

Let $i$ be the largest index with $v(\xi_i)<0$ and put
$r=-v(\xi_i)>0$. We claim that
\begin{equation}\label{ordercomparison}
            |v(\xi_j)|\le Cr \qquad\text{whenever }\xi_j\ne0 .
\end{equation}
For $j=i$ this is immediate. For $j\ne i$ use the image of $F_{ij}$
in $k[X,Y]$. It is a nonzero polynomial vanishing at
$(\xi_i,\xi_j)$. Since both coordinates are nonzero, each monomial
with nonzero coefficient has nonzero value there. At least two terms
must attain the minimum valuation, since otherwise their sum could
not vanish. If their exponent pairs are $(a,b)$ and $(a',b')$, then
$(a-a')v(\xi_i)+(b-b')v(\xi_j)=0$. We have $b\ne b'$, since
$v(\xi_i)\ne0$ and the pairs are distinct. Now $|a-a'|\le C$ and
$|b-b'|\ge1$ give \eqref{ordercomparison}. The index $i$ is the
last index with a pole in the chosen ordering. An earlier pole can
have larger order. The estimate also controls the positive value of
a generator that vanishes at this place, which will be needed for
the denominator $h$.

\stage{Step 2. One choice of $z$ for all components}
Put $u=-g/h$. Take $z_0=0$ unless $\operatorname{char} A=p>0$ and
$\dd u=0$ in $\Omega_{L/K}$. In this exceptional case choose
$z_0=x_j$ with $\dd x_j\ne0$, which is possible because the
differentials of the generators span the one-dimensional space
$\Omega_{L/K}$. Choose positive integers $n_1,\ldots,n_s$ and set
\begin{equation}\label{powers}
 n_1>\max\{m,2C\},\qquad n_{j+1}>Cn_j\quad(1\le j<s),\qquad
 z=z_0+\sum_{j=1}^s x_j^{n_j}.
\end{equation}
In characteristic $p>0$ choose every $n_j$ divisible by $p$.

For each field $F$ from Step~1 use a bar for the images of elements
of $A$ in $F$.
The term $\xi_i^{n_i}$ has a pole of order $n_i r$.
For $j<i$ the pole order of $\xi_j^{n_j}$ is at most $Cn_jr<n_i r$
by \eqref{ordercomparison} and \eqref{powers}. No term with $j>i$
has a pole.
The pole order of $\bar z_0$ is at most $Cr$, where we take the pole
order of zero to be zero. Thus $v(\bar z)=-n_i r$.

If $\bar h\ne0$, put $\bar u=-\bar g/\bar h$. Since $g,h$ occur in
the list of generators, \eqref{ordercomparison} bounds the pole order
of $\bar u$ by $2Cr$, also when $\bar g=0$. Hence
$v(\bar u-\bar z)=-n_i r<0$. In particular $\bar u-\bar z$ does
not belong to $k$. On a vertical component this excludes the equality
$\bar u-\bar z=\bar c$ for every $c\in D$, so $G+ch$ does not vanish
identically there. If $\bar h=0$, then $\bar g\ne0$ by the hypothesis
on $g,h$, and the same conclusion follows.

\stage{Step 3. Separability and degree}
For $F=L$ we have $v(U)=-n_i r$ with $U=u-z$. Distinct powers of $U$
have distinct valuations, so no nonzero polynomial over $K$ vanishes
at $U$. Thus $L/K(U)$ is algebraic and finitely generated, hence
finite. It is separable in characteristic zero. In characteristic
$p$ the choice of exponents gives $\dd U=\dd u-\dd z_0\ne0$, so
the separability test applies.

Set $e=n_i r$. Every nonzero polynomial in $U$ over $K$ has value
in $e\Z$ by the unique term of smallest valuation. Taking quotients
and using $v(U)=-e$ gives $v(K(U)^\times)=e\Z$. Choose $\pi\in L$
with $v(\pi)=1$. In a linear combination of
$1,\pi,\ldots,\pi^{e-1}$ over $K(U)$, the nonzero summands have
distinct valuations modulo $e$. A nontrivial combination cannot
vanish. It follows that $[L:K(U)]\ge e>m$. In characteristic $p$
the integer $e$ may be divisible by $p$. Separability has already
been checked by the differential.
\end{proof}

The comparison can also be made globally on each curve. This gives
a second proof of Lemma~\ref{pencil}\textup{(ii)} with a stronger
growth condition on the exponents and no choice of a distinguished
place.

\begin{proof}[Alternative proof of \textup{(ii)} by degrees of pole divisors]
Keep the generators, the primitive relations $F_{ij}$ and the
constant $C$ of Step~1. Use the same pairs $(F,k)$, so that
$F=k(\xi_1,\ldots,\xi_s)$ has transcendence degree one over $k$.

\stage{Step 1. Measure the total pole degree}
Let $Y_F$ be the normal projective integral curve over $k$ with
function field $F$ \cite[Tag 0BY1]{Stacks}. Set $d(0)=0$ and, for
$w\in F^\times$, put
\[
 d(w)=\sum_{P\in Y_F\ \text{closed}}[\kappa(P):k]\,
          \max\{0,-\operatorname{ord}_P(w)\}.
\]
If $w$ is algebraic over $k$, then $d(w)=0$. Indeed, a pole
would give a unique term of least order in a polynomial relation
over $k$. If $w$ is transcendental, the morphism
$Y_F\to\mathbb P^1_k$ defined by $w$ pulls back infinity to the pole
divisor of $w$. Taking degrees gives $d(w)=[F:k(w)]$
\cite[Tags 0BY1, 0AYY and 0AYZ]{Stacks}. This equality uses the
full degree, including any inseparable part.

The valuation inequalities at the closed points give
$d(v+w)\le d(v)+d(w)$ and $d(vw)\le d(v)+d(w)$. Also
$d(w^n)=nd(w)$ for $n\ge1$, and $d(1/w)=d(w)$ for $w\ne0$
since $k(w)=k(1/w)$.

\stage{Step 2. Compare the generators}
Let $i$ be the largest index with $\xi_i$ transcendental over $k$.
For every $j$ we have $d(\xi_j)\le C d(\xi_i)$. This is immediate
for $j=i$ and for $\xi_j$ algebraic over $k$. Otherwise specialize
the reduced relation $F_{ij}(X,Y)$ at $Y=\xi_j$. The resulting
polynomial in $X$ is nonzero by transcendence of $\xi_j$ and
primitivity over $D$. It has $\xi_i$ as a root and degree at most
$C$. With $E=k(\xi_i,\xi_j)$ the tower law gives
\[
 d(\xi_j)=[F:E][E:k(\xi_j)]\le C[F:E]\le C d(\xi_i).
\]

\stage{Step 3. Choose the powers simultaneously}
Use $u=-g/h$ and the same differential correction $z_0$ as before.
Choose positive integers $n_i$ successively with
$n_i>m+3C+C\sum_{j<i}n_j$ for each $i$, all divisible by $p$
in characteristic $p$. Put $z=z_0+\sum_j x_j^{n_j}$.
If $\bar h\ne0$, write $\bar u=-\bar g/\bar h$,
$\bar U=\bar u-\bar z$. Then $d(\bar u)\le2C d(\xi_i)$ and
$d(\bar z_0)\le C d(\xi_i)$. All terms indexed by $j>i$ have
degree zero. Solving for $\xi_i^{n_i}$ in the expression for
$\bar U$ and applying subadditivity gives
\[
 \begin{aligned}
 n_i d(\xi_i)&\le d(\bar U)+d(\bar u)+d(\bar z_0)
                        +\sum_{j<i}n_jd(\xi_j),\\
 d(\bar U)&\ge\left(n_i-3C-C\sum_{j<i}n_j\right)d(\xi_i)>m .
 \end{aligned}
\]
Here $d(\xi_i)\ge1$. Thus on each vertical component with
$\bar h\ne0$ the ratio cannot be the image of any $c\in D$.
When $\bar h=0$ we have $\bar g\ne0$ directly. This excludes all
vertical divisors of $G+ch$ for $G=g+hz$. On the generic curve
$[L:K(U)]=d(U)>m$, and separability follows in characteristic
$p$ from $\dd U=\dd u-\dd z_0\ne0$, and in characteristic zero
automatically.
\end{proof}

Both arguments exclude vertical divisors for every parameter.
Lemma~\ref{curve} then selects parameters giving a single reduced
closed point on the generic curve. For example, in
$\F_2[t,X]$ every member $X^2+X+c$ with $c\in\F_2[t]$ avoids
vertical divisors over $\F_2[t]$ and the ratio has nonzero
differential, yet $c=0$ gives two distinct horizontal components.

\begin{proof}[Second proof of \textup{(i)}]
Use only Step~1 of the first proof to obtain $g_0$ and $J$.
Choose $0\ne g\in g_0+J$, possible since $J\ne0$.
No height-one divisor of $g$ contains $I$, hence none contains $J$.
By prime avoidance choose $0\ne h\in J$ outside these finitely many
divisors, taking any nonzero $h\in J$ if $g$ is a unit.
Apply part~\textup{(ii)} with any $m\ge1$. Then
$(G,h)=(g,h)$ and $G+ch=g+h(z+c)\in g_0+J$ for all $c\in D$.
Moreover $\dd U\ne0$ since $\Omega_{L/K(U)}=0$ and
$\dim_L\Omega_{L/K}=1$. Thus $G,h$ satisfy \textup{(i)} with
$c_0=0$ and $d=1$. The generic degree can be made greater than any
given bound.
\end{proof}

\subsection{Prime radicals and the length of the nilradical}
A single reduced point on the generic curve accounts for exactly
one horizontal minimal prime. Once vertical components have been
excluded, embedded primes can still prevent an equation from
generating its radical. The next theorem measures the resulting
nilradical and identifies its support.

For a two-dimensional domain $A$ of finite type over $\Z$, write
$C_A=\widebar{A}/A$ and let $H_A$ be the sum of the finite-length
$A$-submodules of $C_A$. The normalization is finite
\cite[Tags 0335 and 0BI1]{Stacks}, so $C_A$ is Noetherian.
Consequently $H_A$ is a finite subsum and has finite length.
Write $\ell_A(N)$ for the length of an $A$-module $N$ and
$(0:_N f)$ for the kernel of multiplication by $f$ on $N$.

\begin{thm}\label{congruence}
Let $A$ be a two-dimensional domain of finite type over $\Z$,
$0\ne I\subseteq A$ an ideal, $a\in A$, and $T=V_A(I+(a))$.
There exist infinitely many distinct height-one primes of the form
$P=\sqrt{fA}$ with $f\in a+I$ if and only if no height-one prime
contains $I+(a)$.

Assume that no height-one prime contains $I+(a)$. Then $T$ is a
finite set of closed points, possibly empty, and the following hold.
\begin{enumerate}
\item[\textup{(i)}] Fix an admissible $D$, put $K=\Frac D$ and let
$E_0\subseteq\Max A\setminus T$ be finite. There are infinitely many
pairs $(f,P)$ with $f\in a+I$ outside every member of $E_0$ and
with pairwise distinct horizontal height-one primes $P=\sqrt{fA}$
such that $A_K/fA_K$ is a finite separable field extension of $K$,
$fA_P=PA_P$, and the nilradical $P/fA$ of $A/fA$ has finite length
with
\begin{equation}\label{defect}
 \Ass_A(P/fA)=\Supp_A(P/fA)=\{M\in T:\depth A_M=1\}.
\end{equation}
\item[\textup{(ii)}] The coset $a+I$ contains a prime element if and only if
$\depth A_M=2$ for every $M\in T$. In this case every pair $(f,P)$
in \textup{(i)} satisfies $fA=P$. If the depth condition fails,
no element of the coset generates a nonzero prime ideal.
\end{enumerate}

Independently of the residue class, put $C_A=\widebar{A}/A$ and
let $H_A$ be its largest finite-length $A$-submodule.
For every $0\ne f\in A$ such that $P=\sqrt{fA}$ is a height-one
prime and $fA_P=PA_P$, the map $x+fA\mapsto x/f+A$ gives the
following $A$-module isomorphism and length formula.
\begin{equation}\label{lengthbound}
 \begin{aligned}
 P/fA &\simeq (0:_{C_A} f)=(0:_{H_A} f),\\
 \ell_A(P/fA)&=\ell_A(H_A)-\ell_A(fH_A)\le \ell_A(H_A).
 \end{aligned}
\end{equation}
The upper bound is attained precisely when $fH_A=0$.
For each fixed $A$, the choice $I=\Ann_A H_A$, $a=0$ gives
infinitely many equations as in \textup{(i)} attaining the bound
with pairwise distinct prime radicals.
\end{thm}

\begin{proof}
Steps~1 and~2 prove the assertion about prime radicals with an
arbitrary finite avoidance set. In Steps~3 and~4 we determine
which closed points must be added to this set to obtain
\eqref{defect}.

\stage{Step 1. The common zero set}
If $I+(a)\subseteq Q$ for a height-one prime $Q$, then $f\in Q$
for every $f\in a+I$. Any height-one prime $\sqrt{fA}$ would be
contained in $Q$, hence equal to $Q$. This proves necessity.

Conversely assume there is no such $Q$. Since $I\ne0$, the zero
prime does not belong to $T$ either. Every member of $T$ therefore
has height two and is minimal over $I+(a)$. It follows that $T$ is
finite, with $T=\varnothing$ allowed. Every $f\in a+I$ belongs to
all members of $T$ because $I+(f)=I+(a)$.

\stage{Step 2. Specialization and contraction}
Fix an admissible $D$, put $K=\Frac D$, $L=\Frac A$, and let
$E\subseteq\Max A\setminus T$ be any finite set. We first choose
the pencil and the progression, then specialize on the generic curve.

\smallskip
\noindent\emph{Control of the closed fibers.}
Take $g,h,c_0,d$ from Lemma~\ref{pencil}\textup{(i)}. For every
$c\in c_0+dD$ the element $f_c=g+ch$ lies in $a+I$, avoids $E$ and
lies in no vertical height-one prime. In mixed characteristic this
is a single progression of integers. Indeed, for the final pencil
Lemma~\ref{badfib}(2) gives a finite list of rational primes at
which a component could occur for some integer $c$. Let $b$ be
the bound in Lemma~\ref{badfib}(1). For $p\le b$ on the list,
$g$ is nonzero at the generic point of every component over $p$,
so $c\equiv0\pmod p$ is allowed. For $p>b$ at most $b$ residues
are excluded, at most one per component. The Chinese remainder
theorem thus gives a progression valid at all primes, including
those below points of $T$. At such a point $f_c$ vanishes, but it
remains nonzero at the generic point of each component through it.

\smallskip
\noindent\emph{The whole generic fiber.}
The ideal $(g,h)A_K$ is the unit ideal. Otherwise a maximal ideal
containing it would contract to a horizontal height-one prime of
$A$ containing both $g$ and $h$. Since $(f_c,h)=(g,h)$, the image
of $h$ is a unit modulo $f_cA_K$. Thus, with $u=-g/h$, we have
\[
 A_K/f_cA_K \ \simeq\ A_K[1/h]/(u-c)A_K[1/h].
\]
The differential condition in Lemma~\ref{pencil}\textup{(i)}
makes $u$ transcendental over $K$ and $L/K(u)$ finite separable.
Lemma~\ref{curve} for the trivial line bundle gives infinitely many
$c\in c_0+dD$ for which this quotient is a field, separable of
degree $[L:K(u)]$ over $K$.

In mixed characteristic, write $F(U,Y)$ for the minimal polynomial
in Lemma~\ref{curve} and $\beta(U)$ for the nonzero polynomial
inverted there. The substitution $U=c_0+dV$ identifies $\Q(U)$
with $\Q(V)$, so $F(c_0+dV,Y)$ remains irreducible over $\Q(V)$.
The integral specialization result following Definition~\ref{ihi}
gives infinitely many $n\in\Z$ such that
\[
   \beta(c_0+dn)\ne0,\qquad
   F(c_0+dn,Y)\ \text{is irreducible in }\Q[Y].
\]
Indeed the first condition omits only finitely many integers.
Thus $c=c_0+dn$ retains every closed fiber condition. The argument
requires neither rationality nor geometric integrality of the
generic curve over $\Q$.

\smallskip
\noindent\emph{Contraction to the surface.}
Fix one such $c$ and write $f=f_c$. Transcendence of $u$ implies
$f\ne0$, and the nonzero field quotient implies $f$ is a nonunit.
Let $Q$ be any minimal prime of $fA$. It has height one by the
principal ideal theorem, and the closed fiber conditions give
$Q\cap D=(0)$. Consequently $QA_K$ is a proper prime containing
the maximal ideal $fA_K$, so $QA_K=fA_K$. Each such $Q$ is recovered
by contraction. Hence there is a unique minimal prime, and
\begin{equation}\label{horizontalradical}
       P:=\sqrt{fA}=fA_K\cap A
         =\{x\in A:d'x\in fA\ \text{for some }0\ne d'\in D\}.
\end{equation}
Since $PA_K=fA_K$ and $(A_K)_{PA_K}=A_P$, we have $fA_P=PA_P$.
Distinct parameters supplied by Lemma~\ref{curve} give distinct
maximal ideals of $A_K$ and hence distinct contractions to $A$.
This proves the assertion about prime radicals.

In particular, \eqref{horizontalradical} identifies $P/fA$ with
the kernel of $A/fA\to A_K/fA_K$, that is, the $D$-torsion
submodule of $A/fA$. For $D=\Z$ this is precisely the torsion
subgroup of the additive group of $A/fA$. It can be nonzero even
when the generic quotient is a number field.

\stage{Step 3. Depth-one points and the normalization}
For any $0\ne r\in A$ and $M\in\Max A$ containing $r$, regularity
of $r$ on $A_M$ gives
\begin{equation}\label{depthdrop}
 M\in\Ass_A(A/rA)
 \ \Longleftrightarrow\
 \depth_{A_M}(A_M/rA_M)=0
 \ \Longleftrightarrow\
 \depth A_M=1 .
\end{equation}
For the first equivalence, localization at $M$ preserves and
reflects association of $M$ \cite[Tag 0310]{Stacks}. In the local
ring the maximal ideal is associated precisely when it contains
no regular element on the nonzero quotient \cite[Tag 00LL]{Stacks}.
The second equivalence follows from the depth formula for a regular
element \cite[Tag 090R]{Stacks}, \cite[\S1.2]{BH}.

Set $B=\widebar{A}$ and $\Sigma=\{M\in\Max A:\depth A_M=1\}$.
We claim that
\begin{equation}\label{depthsupport}
 \Sigma=\Ass_A C_A\cap\Max A=\Ass_A H_A=\Supp_A H_A .
\end{equation}
For the last two equalities, a maximal ideal associated to $C_A$
annihilates a nonzero element generating a simple submodule, which
is contained in $H_A$. Conversely $H_A\subseteq C_A$ and $H_A$
has finite length, so its support consists of maximal ideals, all
of which are associated \cite[Tag 02CE]{Stacks}.

For the first equality choose $0\ne s\in A$ with $sB\subseteq A$
by clearing denominators of finitely many module generators of $B$.
The map $b+A\mapsto sb+sA$ embeds $C_A$ in $A/sA$ by cancellation
of $s$. Every maximal ideal associated to $C_A$ therefore has depth
one by \eqref{depthdrop}.

Conversely, suppose $M\in\Sigma$. We have $s\in M$, since $A_s=B_s$
is normal and every two-dimensional normal local ring has depth two
by Serre's criterion \cite[Tag 031S]{Stacks}. Thus
$M\in\Ass_A(A/sA)$ by \eqref{depthdrop}. Choose $y\in A\setminus sA$
with $My\subseteq sA$. We show that $y/s\in B$.

Finiteness and integrality make $B$ a two-dimensional domain of
finite type over $\Z$. Thus every maximal ideal of $B$ has height
two by the same dimension formula used for $A$. For every height-one
prime $\mathfrak q$ of $B$, its contraction is nonmaximal in $A$,
since in an integral extension every prime above a maximal ideal
is maximal. Choose
$t\in M\setminus(\mathfrak q\cap A)$. As $ty/s\in A$, we have
$y/s=(ty/s)/t\in B_{\mathfrak q}$. The height-one intersection
formula for a Noetherian normal domain \cite[Tag 031T, part (2)]{Stacks}
gives
\begin{equation}\label{normalintersection}
       B=\bigcap_{\htop_B\mathfrak q=1}B_{\mathfrak q}
           \quad\text{inside }\Frac A .
\end{equation}
Thus $y/s\in B\setminus A$, and its class in $C_A$ has annihilator
$M$. This proves \eqref{depthsupport}, so $\Sigma$ is
finite even when $C_A$ has one-dimensional support.

\stage{Step 4. Support, length and avoidance}
Let $0\ne f\in A$ be any element with $P=\sqrt{fA}$ a height-one
prime and $fA_P=PA_P$. The argument in this step applies to
horizontal and vertical $P$ alike.

\smallskip
\noindent\emph{Support.}
Put $N=P/fA$. This finite module is supported on $V_A(P)$ and
$N_P=0$, so every prime in its support is maximal. If $N\ne0$, the
Noetherian ring $A/\Ann_A N$ has dimension zero by
\cite[Tag 00L2]{Stacks} and is Artinian. Hence $N$ has finite length
in all cases. Conversely, finite length of $P/fA$ forces $N_P=0$,
since $P$ is nonmaximal. This explains the local hypothesis in
\eqref{lengthbound}.

Consider the exact sequence
\[
       0\longrightarrow N\longrightarrow A/fA
           \longrightarrow A/P\longrightarrow0 .
\]
Every nonzero element of $A/P$ has annihilator $P$. An element of
$A/fA$ whose annihilator is maximal therefore maps to zero in $A/P$.
Conversely, annihilators of elements of $N$ are unchanged in $A/fA$.
By finite length and \eqref{depthdrop} we obtain
\begin{equation}\label{asspencil}
 \Supp_A N=\Ass_A N=\Ass_A(A/fA)\cap\Max A=\Sigma\cap V_A(f).
\end{equation}

\noindent\emph{The kernel in the normalization.}
We show that $P=fB\cap A$. Lying over gives a prime of $B$ above
$P$, necessarily containing $fB$, so $fB\cap A\subseteq P$.
For the other inclusion take $x\in P$ and let $\mathfrak q$ be any
height-one prime of $B$. If $f\notin\mathfrak q$, then
$x/f\in B_{\mathfrak q}$. Otherwise $\mathfrak q\cap A$ is a
nonmaximal prime containing $P$ by Step~3, so it equals $P$.
Now $x/f\in A_P\subseteq B_{\mathfrak q}$ by $fA_P=PA_P$.
Equation~\eqref{normalintersection} yields $x/f\in B$.

Consequently the map $x+fA\mapsto x/f+A$ embeds $N$ in $C_A$.
Its image is annihilated by $f$. If $b+A\in C_A$ is annihilated
by $f$, then $fb\in fB\cap A=P$ and the class of $fb$ maps to
$b+A$. Hence $N\simeq(0:_{C_A}f)$. This kernel has finite length,
so it lies in $H_A$ and equals $(0:_{H_A}f)$. Taking lengths in
\[
       0\longrightarrow(0:_{H_A}f)\longrightarrow H_A
         \xrightarrow{\,f\,} fH_A\longrightarrow0
\]
gives \eqref{lengthbound}, with equality in the bound exactly when
$fH_A=0$.

\smallskip
\noindent\emph{The avoidance set.}
For the given $E_0$ choose $E=E_0\cup(\Sigma\setminus T)$, which
is finite by \eqref{depthsupport} and disjoint from $T$. Apply
Step~2 with this $E$. Each resulting $f$ vanishes at all points
of $T$ and at no point of $\Sigma\setminus T$. Thus
\eqref{asspencil} gives \eqref{defect} for infinitely many distinct
$P$, proving \textup{(i)}. Parts~\textup{(b)} and \textup{(c)} of
Examples~\ref{depth} illustrate why this additional avoidance matters.

\stage{Step 5. The criterion for prime elements}
If every $M\in T$ has depth two, then for any pair $(f,P)$
in part~(i) the support of $P/fA$ is empty by \eqref{defect}. Hence
$P/fA=0$, so $fA=P$. Conversely, suppose that some
$f\in a+I$ generates a nonzero prime. By the principal ideal theorem,
$\htop(fA)=1$. For $M\in T$ we have $fA\subsetneq M$.
There can be no prime strictly between them, so $A_M/fA_M$ is a
one-dimensional local domain. Its depth is one, and regularity of
$f$ on $A_M$ gives $\depth A_M=2$. This applies to every prime
element in the class, regardless of how it is obtained.

\stage{Step 6. Sharpness for a fixed surface}
Take $I=\Ann_A H_A$ and $a=0$. Since $sB\subseteq A$ in Step~3,
$s$ annihilates $C_A$ and
$0\ne s\in I$. Moreover $V_A(I)=\Supp_A H_A=\Sigma$ by finite
generation and \eqref{depthsupport}. Hence no height-one prime contains $I$.
When $H_A=0$ the same choice gives $I=A$ and $T=\varnothing$.
Apply \textup{(i)} to this class. Every resulting $f\in I$ annihilates
$H_A$, so $P/fA\simeq H_A$ for infinitely many distinct primes $P$.
\end{proof}

There is another way to identify the contribution of the
normalization. It computes the largest finite-length submodule
of $A/rA$ for every nonzero $r$ before imposing the conditions on
$\sqrt{rA}$.

\begin{proof}[Alternative proof of \eqref{depthsupport} and \eqref{lengthbound}]
Let $A$ be a two-dimensional domain of finite type over $\Z$,
$B=\widebar{A}$ and $C_A=B/A$. For $0\ne r\in A$, multiplication
by $r$ on $0\to A\to B\to C_A\to0$ gives the exact sequence
\[
 0\longrightarrow(0:_{C_A}r)
   \xrightarrow{\ \delta_r\ }A/rA\longrightarrow B/rB
   \longrightarrow C_A/rC_A\longrightarrow0,
 \qquad \delta_r(b+A)=rb+rA .
\]
Here injectivity follows by cancellation in $B$. An element of
$A$ maps into $rB$ precisely when it has the form $rb$ with
$b+A\in(0:_{C_A}r)$.

\stage{Step 1. The finite-length part of $A/rA$}
We claim that $B/rB$ has no nonzero finite-length $A$-submodule.
Otherwise a simple submodule supplies a nonzero class $v$ annihilated
by some $M\in\Max A$. Then $Bv$ is a nonzero cyclic module over
$B/MB$, a finite-dimensional algebra over $A/M$ by finiteness of
the normalization. Hence $Bv$ contains a simple $B$-submodule.
Some maximal ideal $N$ of $B$ would therefore be associated to
$B/rB$, which is impossible by \cite[Tag 031T, part (1)]{Stacks}.
Indeed, every associated prime of $B/rB$ has height one, whereas
every maximal ideal of $B$ has height two.

Every finite-length submodule of $A/rA$ consequently lies in the
image of $\delta_r$. Its inverse image has finite length and lies
in $H_A$. Conversely $\delta_r((0:_{H_A}r))$ has finite length.
This identifies it as the largest finite-length submodule of $A/rA$.

\stage{Step 2. Recover the depth-one points}
Choose $0\ne s\in A$ with $sB\subseteq A$. Taking $r=s$ identifies
the largest finite-length submodule of $A/sA$ with $H_A$.
An element whose annihilator is a maximal ideal generates a simple
submodule. Since every associated prime of $H_A$ is a maximal ideal,
we obtain
\[
       \Ass_A(A/sA)\cap\Max A=\Ass_A H_A .
\]
By \eqref{depthdrop} these are the depth-one maximal ideals
containing $s$. All depth-one maximal ideals contain $s$, since
$A_s=B_s$ is normal and every maximal localization of $A$ has
dimension two. The same simple-submodule argument for $C_A$ and
the finite length of $H_A$ give \eqref{depthsupport}.

\stage{Step 3. Recover the length formula}
Suppose $0\ne f\in A$, $P=\sqrt{fA}$ is a height-one prime and
$fA_P=PA_P$. The finite module $P/fA$ is supported on $V_A(P)$
and vanishes at $P$, so its support consists of maximal ideals.
If $P/fA$ is nonzero, the ring $A/\Ann_A(P/fA)$ is therefore
zero-dimensional and Noetherian, hence Artinian. Thus $P/fA$ has
finite length in all cases.
The quotient $A/P$ is a one-dimensional domain. Each of its nonzero
submodules contains a copy of $A/P$, hence has infinite length.
It follows that $P/fA$ is the largest finite-length submodule of $A/fA$.

By Step~1, $\delta_f((0:_{H_A}f))=P/fA$. On the other hand,
$\delta_f((0:_{C_A}f))=(fB\cap A)/fA\subseteq P/fA$ by lying
over applied to $P$. Injectivity now gives
$(0:_{C_A}f)=(0:_{H_A}f)$, and the inverse map on $P/fA$ is
$x+fA\mapsto x/f+A$. Additivity of length gives \eqref{lengthbound}.
\end{proof}

The roles of the generic fiber and the vertical components can be
seen in one residue class. Take $A=\Z[X]$, $I=2A$ and $a=X^2$.
The only common zero is $(2,X)$, where the local ring is regular.
The equation $X^2$ has prime radical $(X)$, but its generic quotient
is nonreduced and $(X)/(X^2)$ is supported on the whole curve
$V_A(X)$. The equation $3(X^2+2)$ has a separable quadratic field
as generic quotient, yet also has the vertical divisor $(3)$.
Finally $X^2+2$ itself generates a prime ideal by Eisenstein's
criterion and Gauss's lemma \cite[Chapter IV, \S\S2--3]{LangAlg}.
All three equations belong to $a+I$.

\subsection{Degrees and lengths in a prescribed residue class}
The uniform bound in Theorem~\ref{congruence} allows the class
to vary. We now fix the class and determine which nilradicals occur
with the prescribed support. Each one can be realized at arbitrarily
large separable degrees on the generic curve.

\begin{cor}\label{arithdegree}
Let $A$ be a two-dimensional domain of finite type over $\Z$, let
$D$ be admissible for $A$, and put $K=\Frac D$. Fix a nonzero
ideal $I$ of $A$ and $a\in A$ such that no height-one prime
contains $I+(a)$. Set $T=V_A(I+(a))$, fix a finite set
$E_0\subseteq\Max A\setminus T$, and put
$\Sigma=\{M\in\Max A:\depth A_M=1\}$. Let $H_A$ be the largest
finite-length submodule of $\widebar{A}/A$ and put $J=\Ann_A H_A$.

Consider pairs $(f,P)$ with $f\in a+I$ outside every member of $E_0$,
$P=\sqrt{fA}$ a horizontal height-one prime, $A_K/fA_K$ a finite
separable field extension of $K$, and $\Supp_A(P/fA)=\Sigma\cap T$.
Then the following statements hold.
\begin{enumerate}
\item[\textup{(i)}] For every integer $m\ge1$ there is an integer
$d>m$ for which infinitely many such pairs have pairwise distinct
$P$ and $[A_K/fA_K:K]=d$. If $\Sigma\cap T=\varnothing$, every
such pair has $P=fA$.
\item[\textup{(ii)}] Up to $A$-module isomorphism the modules $P/fA$
that occur are exactly
\begin{equation}\label{kernels}
 \left\{(0:_{H_A} b): b\in a+I,\quad b\notin M
                 \ \text{for every }M\in\Sigma\setminus T\right\}.
\end{equation}
For each such $b$ and each $m\ge1$ one may choose the pairs in
\textup{(i)} so that $P/fA\simeq(0:_{H_A} b)$ for all of them.
The common degree $d$ may depend on $b$ and $m$.
\item[\textup{(iii)}] A pair with $\ell_A(P/fA)=\ell_A(H_A)$ exists
if and only if
\begin{equation}\label{fixedsharp}
               \Sigma\subseteq T\qquad\text{and}\qquad a\in I+J .
\end{equation}
In this case the pairs in \textup{(i)} can all be chosen to attain the bound.
\end{enumerate}
\end{cor}

\begin{proof}
\stage{Part (i). The generic degree}
Put $E=E_0\cup(\Sigma\setminus T)$, a finite set by
\eqref{depthsupport}.
Use the second proof of Lemma~\ref{pencil}\textup{(i)}, applying
part~\textup{(ii)} with the given $m$. We obtain $G,h$ with no common
height-one divisor such that every $G+ch$, $c\in D$, belongs to $a+I$,
avoids $E$ and has no vertical divisor. Fix this pair and put
$d=[\Frac A:K(-G/h)]>m$. The associated function field extension
is separable.

On $\Spec A_K$ the pair has no common zero. Lemma~\ref{curve},
with the full progression $D$, gives infinitely many distinct closed
points cut out by $f=G+ch$, each of separable degree $d$.
Step~2 of Theorem~\ref{congruence} gives distinct prime radicals $P$
with $fA_P=PA_P$. Equation \eqref{asspencil} and the choice of $E$
give \eqref{defect}. Empty support implies $P=fA$.

\stage{Part (ii). Prescribing the kernel}
For any pair in the statement, localization gives $PA_K=fA_K$,
since $PA_K$ is proper and contains the maximal ideal $fA_K$.
Consequently $fA_P=PA_P$. From \eqref{lengthbound} and
\eqref{asspencil} we have
$P/fA\simeq(0:_{H_A}f)$ and
$\Sigma\cap V_A(f)=\Sigma\cap T$. Thus $b=f$ is allowed in
\eqref{kernels}.

Conversely, take any $b$ occurring in \eqref{kernels}. We impose a
second congruence to keep its action on $H_A$ fixed. Set $I'=I\cap J$.
As in Step~6 of Theorem~\ref{congruence}, $J$ contains a nonzero
conductor element and $V_A(J)=\Sigma$. Thus
$0\ne IJ\subseteq I'$. Since $b-a\in I$ and $b$ avoids
$\Sigma\setminus T$, we obtain
\[
 \begin{aligned}
 V_A(I'+(b))
   &=V_A(I+(b))\cup V_A(J+(b))\\
   &=T\cup(\Sigma\cap V_A(b))=T .
 \end{aligned}
\]
In particular no height-one prime contains $I'+(b)$, and the same
$E_0$ is allowed. Apply part~\textup{(i)} to $b+I'$ and the given
$m$. All resulting $f$ belong to $a+I$ and satisfy
$f-b\in J$. Hence multiplication by $f$ and by $b$ on $H_A$ have
the same kernel, proving the assertion.

\stage{Part (iii). Equality in the uniform bound}
If a pair attains the bound, \eqref{lengthbound} gives $fH_A=0$.
Thus $f\in(a+I)\cap J$ and $a\in I+J$. Moreover $P/fA\simeq H_A$,
so $\Sigma=\Supp_A H_A=\Sigma\cap T$. This proves necessity.
Conversely, \eqref{fixedsharp} gives $b\in(a+I)\cap J$ and leaves
no point of $\Sigma\setminus T$ to avoid. Apply part~\textup{(ii)}
with this $b$. The resulting kernels are all $H_A$.
\end{proof}

The right side of \eqref{kernels} is finite. In fact $H_A$ is
finite as a set, since each of its composition factors is a finite
residue field. Thus the possible lengths can be read from the
actions on a single finite module.

The support requirement in the corollary is essential for
\eqref{fixedsharp}. If it is dropped while all other requirements
on the pairs are retained, equality is possible exactly when
$a\in I+J$ and $E_0\cap\Sigma=\varnothing$. Indeed, an equation
attaining the bound belongs to $J$ and vanishes at every point of
$\Sigma$. Conversely, choose $b\in(a+I)\cap J$. The computation
in part~\textup{(ii)} now gives $V_A((I\cap J)+(b))=T\cup\Sigma$.
Apply part~\textup{(i)} to this smaller class. Its common zero set
still misses $E_0$, and every resulting equation annihilates $H_A$.

The following examples distinguish the common zeros of a residue
class from the additional zeros of a particular equation. The first
two have $\ell_A(C_A)<\infty$. The third has a whole curve of
nonnormal points, yet $\ell_A(H_A)=1$. The fourth shows why
the second condition in \eqref{fixedsharp} is needed even when
$\Sigma=T$.

\begin{examples}\label{depth}
\textup{(a)} \emph{A common zero of depth one.}
Let $k$ be a finite field, $B=k[x,y]$, $\m=(x,y)^2B$ and $A=k+\m$.
The ring $A$ is generated over $k$ by the monomials of degrees two and
three, since every monomial of higher degree is a product of these.
Moreover $B=A+Ax+Ay$ is finite over $A$, so $\dim A=2$. Since
$x=x^3/x^2$ and $y=y^3/y^2$ lie in $\Frac A$ and $B$ is normal,
$B=\widebar{A}$. The ideal $\m$ is maximal in $A$.
For $0\ne r\in\m$, the class of $rx$ in
$A/rA$ is nonzero since $x\notin A$. Its annihilator contains $\m$
because $x\m\subseteq A$, so it is exactly $\m$. Equation
\eqref{depthdrop} gives $\depth A_\m=1$. Thus no nonzero principal
prime passes through $\m$, although Theorem~\ref{congruence} with
$a=0$, $I=\m$ gives infinitely many prime radicals through $\m$.

To see the defect explicitly, put $f=y^2-x^3$. The quotient $B/fB$
is $k[t^2,t^3]$ under $x\mapsto t^2$, $y\mapsto t^3$. Indeed a
remainder $a(x)+yb(x)$ modulo $f$ maps to a sum of even and odd
powers of $t$, so its vanishing forces both coefficients to vanish.
Since $fB\subseteq\m\subseteq A$, its contraction to $A$ is
$P=fB$, a prime ideal of $A$. Also $P^2=f^2B\subseteq fA$, so $\sqrt{fA}=P$.
Multiplication by $f$ gives $P/fA\simeq B/A$, a two-dimensional
$k$-space with basis represented in $B/A$ by $x,y$. It is annihilated
by $\m$. Here $H_A=C_A$ and $\ell_A(P/fA)=\ell_A(H_A)=2$.
Indeed $P/fA$ vanishes at $P$, since $\m$ strictly contains $P$,
so the local equality in \eqref{lengthbound} holds.

For instance, let $k=\F_5$ and $D=k[x^2]$, which is admissible since
$\Frac A=k(x,y)$ and $\dd(x^2)\ne0$. The image of $x^2$ in $A/P$
is $t^4$, so $P$ is horizontal. Inverting $D\setminus\{0\}$ annihilates
$P/fA$, since $x^2\in\m$. Identify $K$ with $k(t^4)$ by the induced
map. The domain $(A/P)\otimes_D K$ lies in $k(t)$ and contains
$t=t^5/t^4$, since $xy$ maps to $t^5$. Thus $A_K/fA_K\simeq K[t]=k(t)$.
This extension is separable of degree four, since $Y^4-U$ is
Eisenstein at $U$ over $k[U]$ and the characteristic is five.
Nevertheless $A/fA$ has nonzero nilpotents.

\smallskip
\noindent\textup{(b)} \emph{Prime and nonprime principal ideals in one residue class.}
Let $B=\Z[x]$ and $A=\Z[2x,x^2,x^3]$. The polynomials in $A$ are
exactly those whose coefficient of $x$ is even, since $x^j\in A$
for every $j\ge2$. Thus $B=A+Ax$ is finite over $A$. Also
$x=(2x)/2\in\Frac A$, so $B=\widebar{A}$ by normality of $B$, and
$\dim A=2$. The class of $x$ generates $B/A$ with annihilator
$\m=(2,2x,x^2,x^3)A$, since $rx\in A$ for $r\in A$ exactly when
$r(0)$ is even. Hence $B/A\simeq A/\m\simeq\F_2$ as $A$-modules.

Multiplication by $2$ embeds $B/A$ in $A/2A$ because $2B\subseteq A$
and $2$ is regular. Thus $\m\in\Ass_A(A/2A)$ and
$\depth A_\m=1$ by \eqref{depthdrop}. For every maximal ideal $M\ne\m$
choose $s\in\m\setminus M$. Then $sB\subseteq A$ gives $A_s=B_s$,
so $A_M$ is regular. Consequently $\Sigma=\{\m\}$ in the notation of
Theorem~\ref{congruence}.

Take $I=3A$, $a=x^2-2$ and $E_0=\varnothing$. Since $2$ is a unit
modulo $3$ and $A[1/2]=B[1/2]$, the inclusion induces
$A/3A\simeq\F_3[x]$. The polynomial $x^2-2$ is irreducible over
$\F_3$, so $T=V_A(I+(a))$ consists of the single maximal ideal
$(3,x^2-2)A$. It differs from $\m$ and has depth two.

For $n\ge0$ put $f_n=x^2-(3n+2)\in a+I$ and $P_n=f_nB\cap A$.
An integer congruent to $2$ modulo $3$ cannot be a rational square,
since a rational number whose square is integral is an integer.
Hence $f_n$ is irreducible over $\Q$. As $f_n$ is monic, $B/f_nB$
is free over $\Z$ and embeds in the quadratic field $\Q[x]/(f_n)$.
Thus $P_n$ is prime. Since $A_{\Q}=B_{\Q}=\Q[x]$, extending $P_n$
to $A_{\Q}$ gives $(f_n)\Q[x]$. The polynomials $f_n$ are distinct
and monic, so these ideals are distinct. Thus the $P_n$ are distinct
horizontal height-one primes and every $A_{\Q}/f_nA_{\Q}$ is a
separable quadratic field.

Lying over gives $\sqrt{f_nA}=P_n$ since $f_nB$ is prime. The
generic field calculation gives $f_nA_{P_n}=P_nA_{P_n}$. Here
$H_A=C_A\simeq\F_2$, and multiplication by $f_n$ acts on it by its
constant term modulo $2$, namely $n\bmod 2$. Thus \eqref{lengthbound}
gives $P_n/f_nA\simeq\F_2$ supported at $\m\notin T$ for even $n$,
and $P_n=f_nA$ for odd $n$.
For even $n$ one can see the torsion in \eqref{horizontalradical}
directly. The polynomial $xf_n$ belongs to $A$ because its linear
coefficient is even. It does not belong to $f_nA$, since $x\notin A$,
but $2xf_n\in f_nA$. Thus its class generates $P_n/f_nA$.

Both cases occur infinitely often in the same residue class.
The additional avoidance of $\Sigma\setminus T$ in Step~4 of
Theorem~\ref{congruence} excludes exactly the even parameters in this
family. This is why the conclusion $P=fA$ for depth-two common zeros
is stated for pairs satisfying \eqref{defect}.

\smallskip
\noindent\textup{(c)} \emph{A one-dimensional nonnormal locus with a single depth-one point.}
Keep $B=\Z[x]$, write $y=x^2$, $R=\Z[y]$ and $J=(4,2y)R$, and take
\[
        A=\Z[y,4x,2xy]=R\oplus xJ\ \subseteq\ B=R\oplus xR .
\]
The equality follows from $x^2=y\in R$. The element $x$ is integral
over $A$ and $x=(4x)/4\in\Frac A$. Thus $B=\widebar{A}$, and $A$
is a two-dimensional domain of finite type over $\Z$.

The map $r\mapsto rx+A$ induces an $R$-module isomorphism
$R/J\simeq C_A$. For $j\in J$ we have $(xj)(rx)=yjr\in A$, so the
$A$-action on $C_A$ factors through the surjection
$A\to R/J$, $r+xj\mapsto r+J$. In particular the support of $C_A$
is the curve $V_A(2,4x,2xy)$ with reduced coordinate ring $\F_2[y]$.
Indeed the radical of $J$ in $R$ is $(2)$, and the preimage of
$(2)/J$ under this surjection is $(2,4x,2xy)A$. This is precisely
the nonnormal locus, since normalization commutes with localization
\cite[Tag 0307]{Stacks}.

Under this identification, $2C_A$ is generated by the nonzero class
$2x+A$ and is annihilated by the maximal ideal
$M_0=(2,y,4x,2xy)A$. It therefore has length one. On the other hand,
$C_A/2C_A$ is the regular module over the quotient $\F_2[y]$ of $A$.
Every nonzero submodule is a nonzero ideal in this polynomial ring
and has infinite length. Hence the image of any finite-length
submodule of $C_A$ in $C_A/2C_A$ is zero. We conclude that
$H_A=2C_A$ and, by \eqref{depthsupport}, $\Sigma=\{M_0\}$.

Now take $I=3A$, $a=y-8$, $f_0=y-8$ and $f_1=y-5$. Both equations
belong to $a+I$. Since $A[1/2]=B[1/2]$, reduction modulo $3$ gives
$A/3A\simeq\F_3[x]$. The image of $a$ is $x^2+1$, irreducible over
$\F_3$. Thus $T$ consists of a single regular point, distinct from
$M_0$.

For $i=0,1$ the ideal $f_iB$ is prime, since the corresponding quadratics
in $x$ are monic and $8$ and $5$ are nonsquares in $\Q$. Lying over gives $P_i=\sqrt{f_iA}=f_iB\cap A$.
Each $A_{\Q}/f_iA_{\Q}$ is a separable quadratic field, so $P_i$
is horizontal of height one and $f_iA_{P_i}=P_iA_{P_i}$. On
$H_A\simeq A/M_0$, multiplication by $f_0$ is zero and multiplication
by $f_1$ is the identity. Formula \eqref{lengthbound} gives
\[
          P_0/f_0A\simeq A/M_0,\qquad P_1=f_1A .
\]
Thus $f_0$ attains the uniform bound but acquires an embedded point
outside $T$, while $f_1$ satisfies \eqref{defect}. Avoiding the
single point $M_0$ suffices even though the nonnormal locus is a
curve.

\smallskip
\noindent\textup{(d)} \emph{Two lengths at the same common zero.}
Let $A=\Z[4x,x^2,x^3]\subseteq B=\Z[x]$. Here $B$ is finite over
$A$ since $x$ satisfies a monic quadratic over $A$, and $x=(4x)/4$
lies in $\Frac A$. Thus $\dim A=2$ and $B=\widebar{A}$.
The only restriction on a polynomial in $A$ is that its linear
coefficient be divisible by $4$, since $x^j\in A$ for all $j\ge2$.
Taking this coefficient modulo $4$ identifies $C_A$ with
$\Z/4\Z$, on which $r\in A$ acts by $r(0)\bmod 4$. The filtration
$0\subset 2C_A\subset C_A$ has two simple factors isomorphic to
$A/\m$ for $\m=(2,4x,x^2,x^3)A$. Hence $H_A=C_A$ has length two,
$\Sigma=\{\m\}$ and $J=\Ann_A H_A=(4,4x,x^2,x^3)A$.

Take $I=4A$, $a_1=x^2-2$ and $a_2=x^2$. For either class,
$T=V_A(I+(a_i))=\{\m\}$. Indeed any prime containing $4$ and
$a_i$ contains $2$ and $x^2$, hence also $x^3$ and $4x$ by
considering their squares. All elements of $a_1+I$ act on $H_A$
by multiplication by $2$, while all elements of $a_2+I$ act by
zero. Thus $a_1\notin I+J$ and $a_2\in I+J$. For the pairs in
Corollary~\ref{arithdegree}, the respective kernels are $2H_A$ and
$H_A$, of lengths one and two. In particular the set of common zeros
does not determine the maximum in the class.

For explicit representatives take $D=\Z$, $E_0=\varnothing$ and,
for $n\ge0$, put
\[
       f_{1,n}=x^2-(4n+2),\qquad f_{2,n}=x^2-4(4n+2).
\]
These belong to $a_1+I$ and $a_2+I$, respectively. The positive
integers subtracted from $x^2$ have $2$-adic valuations one and
three, so neither is a rational square. Each $f=f_{i,n}$ is monic
and irreducible over $\Q$, hence $fB$ is prime. By lying over,
$P=\sqrt{fA}=fB\cap A$. Since $A_{\Q}=\Q[x]$, the generic quotients
are separable quadratic fields, the primes are horizontal of height
one and $fA_P=PA_P$. The polynomials in these families are pairwise
distinct and monic, so they generate distinct ideals in $\Q[x]$.
It follows that their contracted primes in $A$ are pairwise distinct.

One can check the two kernels directly. Write $f=x^2-c$ and
$q=\sum_j q_j x^j\in B$. Then $fq\in A$ precisely when
$4\mid cq_1$. The map $fq+fA\mapsto q_1\bmod 4$ therefore identifies
$(fB\cap A)/fA$ with the subgroup of $\Z/4\Z$ annihilated by $c$.
Both subgroups are nonzero and supported just at $\m$, so both
families satisfy \eqref{defect}.
\end{examples}

\subsection{From an equation on a curve to the spectrum}
We apply the congruence theorem to the finite set of curves appearing
in \RW. The construction of a residue class on their union is the
one used in \cite[proof of Theorem 2.10]{WW}. The point here is that
Theorem~\ref{congruence} lifts this class to equations with prime
radical on every two-dimensional domain of finite type over $\Z$.
The uniqueness theorem for the resulting order then applies.

\begin{thm}\label{wiegand}
Let $A$ be a two-dimensional domain of finite type over $\Z$.
Then $\Spec A$ is order-isomorphic and homeomorphic to $\Spec\Z[X]$.
More precisely, for every finite $S\subseteq H_1(A)$ and every
finite $T\subseteq H_2(A)$ there are infinitely many distinct
primes $P=\sqrt{fA}\in H_1(A)\setminus S$ satisfying
\[
       T\subseteq G_A(P),\qquad
       G_A(P)\cap G_A(Q)\subseteq T\quad\text{for every }Q\in S .
\]
Infinitely many such $P$ can be chosen with $P=fA$ if and only if
$\depth A_M=2$ at every $M\in T$. If this fails, no principal
height-one prime lies below all of $T$. The spectrum of the
normalization $\widebar{A}$ always satisfies \RW\ with infinitely
many principal prime witnesses for every finite choice of curves
and points on $\Spec\widebar{A}$.
\end{thm}

\begin{proof}
Fix an admissible base $D$. We first prescribe one function on the
union of the given curves, enlarged to contain $T$. We then lift
this function to $A$ and verify the order axioms.

\stage{Step 1. A single equation on the union of curves}
Enlarge $S$ to a finite set $S'$ by choosing, for each $M\in T$,
a height-one prime contained in $M$. Such a prime exists since
$\htop M=2$. In mixed characteristic one can always choose a
vertical prime for this purpose. Indeed $M\cap\Z=p\Z$ for a
rational prime $p$, and any prime minimal over $pA$ and contained
in $M$ has height one. If $S'$ is still empty, add any height-one
prime of $A$, which exists since $\dim A=2$.

Put $I=\bigcap_{Q\in S'}Q$ and $C=A/I$. The nonzero product of
the members of $S'$ lies in $I$. Every prime containing $I$
therefore contains some $Q\in S'$, and the members of $S'$ are
pairwise incomparable. Thus $I$ is radical with precisely these
minimal primes. Each $A/Q$ has dimension one, so $C$ is a reduced
one-dimensional ring of finite type over $\Z$, and $I\subseteq M$
for every $M\in T$.

By \cite[Corollary 2.8]{WW}, each maximal ideal of $C$ is the radical
of a principal ideal. We recall why this works on the entire union,
even at an intersection of horizontal and vertical curves. Given
$M\in T$, put $\mathfrak n=M/I$ and choose
$r\in\mathfrak n$ outside the finitely
many minimal primes of $C$ by prime avoidance. This is possible
since each component has dimension one and $\mathfrak n$ is maximal.
As $C$ embeds in the product of its minimal prime quotients,
$r$ is a nonzerodivisor. In the one-dimensional local ring
$C_{\mathfrak n}$ the only prime containing $r$ is
$\mathfrak n C_{\mathfrak n}$. The ideal
\[
  J(\mathfrak n)=\{x\in C:x/1\in rC_{\mathfrak n}\}
\]
therefore has radical $\mathfrak n$. Its localization at $\mathfrak n$
is generated by the regular element $r$, and at every other maximal
ideal it is the unit ideal. Thus $J(\mathfrak n)$ is invertible.
Since $\operatorname{Pic}(C)$ is finite by \cite[Theorem 2.7]{WW},
some positive power of $J(\mathfrak n)$ is principal and still has
radical $\mathfrak n$. In particular the construction requires no
comaximality of the distinct components.

For each $M\in T$ we may therefore choose $b_M\in C$ with
$\sqrt{b_MC}=M/I$. Choose $a\in A$ lifting
$\bar a=\prod_{M\in T} b_M$, taking $a=1$ if $T=\varnothing$.
Since $M/I$ is maximal, $V_C(b_M)=\{M/I\}$. The zero set of
$\bar a$ is the union of these singletons. Pulling back along
$A\to C$ gives
\[
 V_A(I+(a))=T,\qquad
 \sqrt{I+(a)}=\bigcap_{M\in T}M,
\]
with empty intersection $A$. In particular no height-one prime
contains $I+(a)$. Together with $I\ne0$ this verifies both ideal
conditions of Theorem~\ref{congruence}.

\stage{Step 2. Verify the prescribed incidences}
Apply Theorem~\ref{congruence}\textup{(i)} to $D$, the class
$a+I$ and $E_0=\varnothing$. This gives infinitely many distinct
horizontal primes $P=\sqrt{fA}$ of height one. For every such
pair we have $I+(f)=I+(a)$ and $V_A(P)=V_A(f)$. Since $V_A(I)$
is the union of the $V_A(Q)$ for $Q\in S'$, we obtain
\begin{equation}\label{incidence}
      V_A(P)\cap\bigcup_{Q\in S'}V_A(Q)
       = V_A(f)\cap V_A(I)
       = V_A(I+(a)) = T .
\end{equation}
If $P$ belonged to $S'$, the left side would contain the
height-one point $P$, whereas $T$ consists of height-two points.
Thus $P\notin S'$. Every member of $T$ strictly contains $P$,
and a point strictly above both $P$ and some $Q\in S$ belongs to
$T$. This proves \RW, also when either prescribed set is empty.
The equality holds in $\Spec A$ because the congruence holds in
$A/I$. In particular it controls the intersections in every closed
fiber, which would be lost upon passing to $\Spec A_K$.

If $\depth A_M=2$ for every $M\in T$, all the chosen pairs satisfy
$P=fA$ by Theorem~\ref{congruence}\textup{(ii)}. Conversely, suppose
an arbitrary principal height-one prime $rA$ lies below all points
of $T$. At each $M\in T$ the local domain $A_M/rA_M$ has dimension
one and hence depth one. As $r$ is regular, $\depth A_M=2$.
This proves necessity without any restriction on the generator or
on the position of $rA$ over $D$.

\stage{Step 3. Apply the order characterization}
We verify \cite[Axioms 2.3]{WW} for $\Spec A$.
The ring $A$ is countable and Noetherian, so there are only countably
many ideals, each determined by a finite tuple of elements. The
spectrum has least element $(0)$ and dimension two. These are
\textup{(P0)}--\textup{(P2)}. The height calculation above gives
$\Max A=H_2(A)$, so the points under consideration are exactly the
maximal ideals.

For \textup{(P3)}, if $Q\in H_1(A)$ then $A/Q$ is a one-dimensional
Jacobson domain. Its maximal ideals are nonzero and have zero
intersection. If there were finitely many, their product would be
nonzero and contained in this intersection. Thus $G_A(Q)$ is infinite.
For \textup{(P4)}, a prime containing two distinct height-one primes
must have height two and be minimal over their sum. There are only
finitely many such primes by Noetherianity. Finally, Step~2 gives
\textup{(P5)}. The exclusion $P\notin S$ in Definition~\ref{conditions}
is automatic for a witness to \textup{(P5)}, since otherwise
\textup{(P3)} would give an infinite upper set contained in $T$.

The same verification applies to $\Z[X]$, itself a two-dimensional
domain of finite type over $\Z$. By the uniqueness theorem of
R.~Wiegand \cite[Theorem 1]{W78}, in the form
\cite[Theorem 2.6]{WW}, any two posets satisfying
\textup{(P0)}--\textup{(P5)} are order-isomorphic. This gives an
order isomorphism $\phi:\Spec A\to\Spec\Z[X]$. For each prime $P$
the set $V_A(P)$ is exactly the set of primes greater than or equal
to $P$, so $\phi(V_A(P))=V_{\Z[X]}(\phi(P))$. Both spectra are
Noetherian. Every closed set is a finite union of such point
closures, so both $\phi$ and $\phi^{-1}$ preserve closed sets.

\stage{Step 4. Normalization}
Since $\widebar{A}$ is finite and integral over $A$
\cite[Tags 0335 and 0BI1]{Stacks}, it too is a two-dimensional
domain of finite type over $\Z$. Its maximal localizations have
dimension two and satisfy Serre's condition $(S_2)$
\cite[Tag 031S]{Stacks}, so all have depth two. Apply Steps~1
and~2 to $\widebar{A}$ with the prescribed curves and points on
its own spectrum. This gives infinitely many principal prime
witnesses there, without any assertion about the principality of
their contractions.
\end{proof}

In particular, the last assertion of Theorem~\ref{wiegand} answers
the question at the end of Saydam's Chapter~III \cite[p.~52]{Say}.
For descent of the incidence condition along finite integral
extensions of the surfaces considered here, compare
\cite[\S2.2 and Lemma 3.2]{SW05}. In this setting \textup{(P3)}
makes the exclusion of the prescribed curves automatic.

A second application gives an intersection of two individually
irreducible zero sets. The depth test also characterizes when both
defining ideals can be prime. For the incidence assertion in
$\Z[X]$, compare McAdam \cite[Lemma 3 and Theorem A]{McA}.

\begin{cor}\label{twoequations}
Let $A$ be a two-dimensional domain of finite type over $\Z$ and
$T\subseteq\Max A$ finite. There exist $f,g\in A$ with
$V_A(f,g)=T$ and $\sqrt{fA},\sqrt{gA}$ distinct height-one primes.
Both ideals $fA,gA$ can be taken prime if and only if
$\depth A_M=2$ for every $M\in T$.
\end{cor}
\begin{proof}
Choose $P=\sqrt{fA}$ through $T$ by Theorem~\ref{wiegand} with
$S=\varnothing$. Use the theorem again with $S=\{P\}$ and the same
$T$ to obtain $Q=\sqrt{gA}$. Since $P\ne Q$, every common upper
bound has height two, and the two inclusions give $V_A(f,g)=T$.
The theorem gives both principal primes in the stated depth range
and excludes even one through a point of depth one.
\end{proof}

Here is an explicit instance in characteristic zero whose generic
curve is not rational.

\begin{ex}\label{elliptic}
Take $A=\Z[x,y]/(y^2-x^3-x-1)$. The polynomial is irreducible over
$\Q(x)$ as a polynomial in $y$, since its cubic right hand side has
odd degree. The same degree argument works over $\F_2(x)$ and
$\F_3(x)$, even in characteristic two. The projective completion of
the generic curve is an elliptic curve, with discriminant
$-16\cdot31$ \cite[Chapter III, \S1]{Sil}. Consider the four primes
$(2),(3),(x,y-1),(x,y+1)$ of height one. The last two quotients
are both $\Z$.

For $n\ge1$ put $c=36^n$. The ideal $(x-c)$ is prime, since its
quotient is $\Z[y]/(y^2-c^3-c-1)$ and
$(6^{3n})^2<c^3+c+1<(6^{3n}+1)^2$. The quotient is free over
$\Z$ and embeds in its quadratic field after tensoring with $\Q$.
On each of the two vertical curves $x-c$ reduces to $x$. On the
two horizontal curves it reduces to $-c$, whose prime divisors
are exactly $2$ and $3$. Thus the intersection with their union is
exactly the three points $(2,x,y-1),(3,x,y-1),(3,x,y+1)$.
All the primes $(x-c)$ are distinct, since their contractions to
$\Z[x]$ are distinct.
\end{ex}

For the polynomial ring $\Z[X,Y]$, the existence of an ambient
height-one witness for a finite family of height-two primes and
height-three points follows from \cite[Theorem 2.8]{LW}. When the
given primes and points lie on a hypersurface $V(F)$, we can also
make the intersection ideal $(F,G)$ prime. This distinguishes the
ambient prime $(G)$ from the prime of the quotient ring in the
setting of \cite[Lemma 3.12, Theorem 3.14 and Propositions 5.4--5.5]{Say}.

\begin{cor}\label{hyp}
Let $U=\Z[X,Y]$, let $F$ be irreducible in $U$, and let $T$ be any
finite set of height-three primes containing $F$. Let $S$ be a finite
set of height-two primes containing $F$. There exist infinitely many
distinct height-two primes $Q$ containing $F$ and lying below every
member of $T$ such that
\[
       V_U(Q)\cap V_U(H)\subseteq T\quad(H\in S).
\]
For each of these choices one can find an irreducible $G\in U$ with
$Q=(F,G)$. Consequently there are also infinitely many distinct
ambient height-one primes $(G)$ below all of $T$ with
$V_U(G)\cap V_U(H)\subseteq T$ for $H\in S$.
\end{cor}
\begin{proof}
Since $U$ is a UFD, $A=U/(F)$ is a domain. For any prime $H$
containing $F$, the localization $A_{H/(F)}$ is $U_H/FU_H$.
The regular local ring $U_H$ has dimension $\htop H$ and $F$ is
a nonzero nonunit there. Thus the quotient is Cohen--Macaulay of
dimension $\htop H-1$ \cite{BH,Mat}, \cite[Tags 00NQ and 02JN]{Stacks}. Every maximal ideal of $U$
has height three by the dimension formula
\cite[Tags 00GB and 02IJ]{Stacks}. Consequently $\dim A=2$, and
the images of $S$ and $T$ in $\Spec A$ have heights one and two,
respectively. This includes the case where $F$ is a prime integer.

Apply Theorem~\ref{wiegand} in $A$. All maximal local rings have
depth two, so we obtain infinitely many distinct principal prime
witnesses. Their inverse images $Q$ in $U$ have height two and
do not belong to $S$. Thus every prime containing $Q$ and $H\in S$
has height three and its image in $\Spec A$ is one of the prescribed
points. This proves the first assertion.

Lift a prime generator of $Q/(F)$ to $G_0\in U$ and factor $G_0$
in $U$. No irreducible factor has zero image in $A$, since the
product has nonzero image. Exactly one factor, counted with
multiplicity, has nonunit image, since the product generates a
nonzero prime ideal in the domain $A$. Denote this factor by $G$.
Its image generates $Q/(F)$, whence $Q=(F,G)$. For $H\in S$,
the containment $F\in H$ gives
$V_U(G)\cap V_U(H)=V_U(Q)\cap V_U(H)$. Finally $(G)$ has height
one, and distinct $Q$ require distinct $(G)$ because $Q=(F)+(G)$.
\end{proof}

In particular, an ambient height-one prime \emph{in} $V(F)$ is necessarily
$(F)$ itself. The primes $(G)$ in Corollary~\ref{hyp} cut out
relative height-one primes on $V(F)$. The existence assertion concerns
this whole hypersurface. An arbitrary subposet of $V(F)$ may omit
all the constructed primes.

\section{Finite incidence conditions on ordered sets}\label{posets}

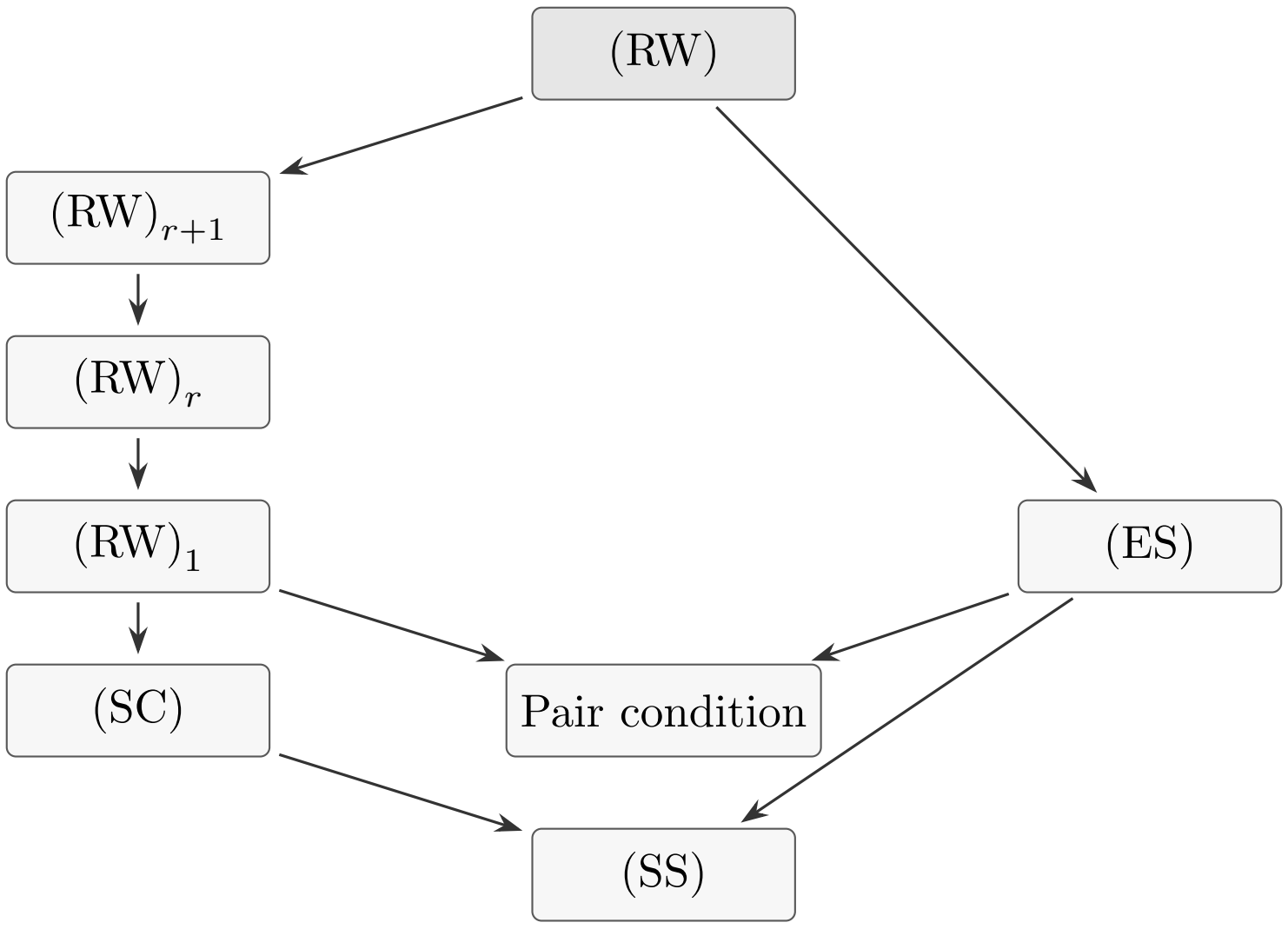
\begin{figure}[htbp]
\centering
\begin{tikzpicture}[x=1cm,y=1cm,
  box/.style={draw=black!65,rounded corners=2pt,minimum height=7mm,
    minimum width=20mm,inner sep=3pt,font=\small,fill=black!3},
  arrow/.style={-{Stealth[length=2.1mm,width=1.45mm]},semithick,
    draw=black!80,shorten >=2pt,shorten <=2pt}]
  \node[box,fill=black!10] (rw) at (0,0) {\RW};
  \node[box] (next) at (-4,-1.25) {$\mathrm{(RW)}_{r+1}$};
  \node[box] (bounded) at (-4,-2.5) {$\mathrm{(RW)}_r$};
  \node[box] (one) at (-4,-3.75) {$\mathrm{(RW)}_1$};
  \node[box] (exc) at (3.7,-3.75) {(ES)};
  \node[box] (sc) at (-4,-5) {\SC};
  \node[box] (pair) at (0,-5) {Pair condition};
  \node[box] (ss) at (0,-6.25) {(SS)};
  \draw[arrow] (rw) -- (next);
  \draw[arrow] (next) -- (bounded);
  \draw[arrow] (bounded) -- (one);
  \draw[arrow] (one) -- (sc);
  \draw[arrow] (one) -- (pair);
  \draw[arrow] (rw) -- (exc);
  \draw[arrow] (exc) -- (pair);
  \draw[arrow] (sc) -- (ss);
  \draw[arrow] (exc) -- (ss);
\end{tikzpicture}
\caption{Implications for countable incidence systems, with $r\ge2$.
Every arrow is strict.}\label{fig:imp}
\end{figure}

The proof of Theorem~\ref{wiegand} allows us to prescribe
arbitrarily many points at once. To see what would be lost by bounding
their number, we compare the restrictions of \RW\ considered in
\cite[Chapter V]{Say}. Colbert \cite{Colbert} uses an order relation
modeled on \textup{(P5)} to construct an invariant that determines
a class of two-dimensional posets up to isomorphism. Here we ask
which individual incidence requirements imply the others.
After proving the implications in Figure~\ref{fig:imp}, we give
countable examples distinguishing the size of the prescribed set
from the restrictions placed on the forbidden lines. The examples
concern ordered sets. No assertion about their realizability as ring
spectra is needed.

\subsection{The conditions and their implications}
Let $X$ be a countable poset of height two with a least element.
The height of an element is the largest length of a chain ending
there, with length measured by the number of strict inequalities.
Call its elements of height two \emph{points} and write $M$ for
their set. Identify each height-one element with the set of points
above it, called a \emph{line}. We require each line to be infinite
and two distinct lines to have finite intersection. In particular
the identification is injective. Conversely the ordered sets in
the examples are obtained from such incidence systems by placing
one least element below all the lines, with the lines ordered below
their incident points.

\begin{defn}\label{posetdefs}
Let $X$ be a countable poset of height two with a least
element, infinite lines and finite intersections of distinct lines.
We use the terminology of \cite[Definition 5.1]{Say} for
smaller comaximals, special and exceptional sequences, and the pair
condition. A witness for a finite family of lines $S$ and a finite point set $T$ is a line $L$ such that
$T\subseteq L$ and $L\cap\bigcup_{H\in S}H\subseteq T$.
\begin{enumerate}
\item Condition \RW\ requires a witness for every $S,T$.
For $r\ge1$, condition $\mathrm{(RW)}_r$ restricts this requirement
to $|T|\le r$.
\item The smaller-comaximals condition \SC\ requires infinitely many
lines through each $t\notin\bigcup_{H\in S}H$ disjoint from all the
members of $S$, for each finite $S$.
\item A \emph{special sequence} is a partition of $M$ into infinitely
many lines. It is \emph{exceptional} if there are infinitely many
witnesses for every finite $T$ and every finite family $S$ of lines
from this partition. We denote the existence of these partitions by
\textup{(SS)} and \textup{(ES)}, respectively.
\item The \emph{pair condition} requires that every point be the
intersection of two distinct lines.
\end{enumerate}
\end{defn}

For any of the conditions $\mathrm{(RW)}_r$ and \RW, one can demand
infinitely many witnesses by adding each earlier witness to $S$.
A line already in $S$ cannot be a witness because it is infinite.
The condition for singletons also gives the empty-set instance.
Indeed, the singleton condition forces infinitely many lines, so a
finite family cannot cover $M$ by finite pairwise intersections.
Choose a point outside the union and apply the singleton condition.

The following argument gives the partition in
\cite[Proposition 5.7]{Say} directly from \SC, starting with any
finite disjoint family. This avoids the appeal there to the
singleton condition via \cite[Proposition 5.2]{Say}. The other
implications below include those of \cite[Propositions 5.6 and
5.8]{Say}.

\begin{prop}\label{sequence}
Let $X$ be a countable poset of height two with a least element,
infinite lines and finite pairwise intersections of distinct lines.
Then $\mathrm{(RW)}_1$ implies both \SC\ and the pair condition.
Under \SC\ every finite family of disjoint lines extends to a
special sequence. Under \RW\ every special sequence is exceptional.
Existence of an exceptional sequence implies the pair condition.
\end{prop}

\begin{proof}
For \SC\ use the singleton condition at a point outside the forbidden
union. For the pair condition choose a line through $t$, then forbid
this line while prescribing $t$. Their intersection is exactly $\{t\}$.

Assume \SC. Applying it with $S=\varnothing$ gives infinitely many
lines. A finite family cannot cover $M$, since any other line meets
its union in only finitely many points. Start with the given disjoint
family and enumerate $M$. At each stage take the first uncovered point.
Apply \SC\ to the lines already chosen and add a disjoint line
through that point. This process continues infinitely, and every
point is eventually covered because it has only finitely many
predecessors in the enumeration.

Under \RW\ one may forbid any finite family from a special sequence
and obtain infinitely many witnesses by successive enlargement.
Finally, given an exceptional sequence and a point $t$, forbid the
partition line through $t$ and prescribe $\{t\}$. The partition line
and any resulting witness intersect exactly at $t$.
\end{proof}

\subsection{Counterexamples}
Saydam \cite[Proposition 5.2, pp.~59--60]{Say} asserts the
equivalence of \SC\ and the singleton condition.
Proposition~\ref{sequence} gives the implication from
$\mathrm{(RW)}_1$ to \SC. The next example disproves the reverse
implication even in the presence of the pair condition.

\begin{ex}\label{smaller}
Start with a countably infinite line $L$ and distinguish $a\in L$.
In each round, for each point $t$ already constructed add a line
through $t$ with countably many fresh points off $L$, using disjoint
fresh sets for the different lines. When $t=a$, include also one
point of $L\setminus\{a\}$ not previously used as this extra point.
Use only the designated old points on each added line. Just one
extra point on $L$ is chosen per round, so a fresh choice is always
possible. Take the union of the rounds, with a least
element below all lines.

This countable poset has infinite lines and finite pairwise intersections.
Given a finite $S$ avoiding $t$, use rounds after all its lines are
present. For $t\ne a$ the new lines through $t$ avoid $S$. For $t=a$,
$L\notin S$, and only finitely many extra points of $L$ can be in
the union of $S$. Thus \SC\ holds. Every line through $a$ meets $L$
away from $a$, so $\mathrm{(RW)}_1$ fails for $S=\{L\}$.
The pair condition nevertheless holds. Two lines added at $a$
in different rounds have distinct extra points on $L$ and meet only
at $a$. At any other point two lines added there in different rounds
also meet only at that point.
\end{ex}

The difficulty in the reverse implication of
\cite[Proposition 5.2]{Say} is the deletion of a forbidden line
through the prescribed point. Other forbidden lines may still
contain that point. Even if none does, applying \SC\ to the
remaining family gives no control over intersections with the
deleted line. In Example~\ref{smaller}, deleting $L$ leaves the
empty family, yet every candidate through $a$ meets $L$ again.

Increasing the permitted size of $T$ makes the condition strictly
stronger at every finite stage.

\begin{ex}\label{hierarchy}
For each $r\ge1$ we construct a poset satisfying $\mathrm{(RW)}_r$
with no line through a distinguished set of $r+1$ points.
Begin with these points and no lines. In each round, for every
subset of at most $r$ old points, including the empty set, put in
one line consisting of exactly those old points and countably many
new ones. Choose the new sets disjointly. All sets remain countable.
A line created after a given finite forbidden family meets its union
only in the chosen old points. Thus every allowed request has
infinitely many witnesses. No line ever contains the initial $r+1$
points and distinct lines meet in at most $r$ points.
An exceptional sequence would give a line through those initial
points by taking $S=\varnothing$. In particular the case $r=1$
gives the pair condition without an exceptional sequence.
Thus the converse of \cite[Proposition 5.8]{Say} fails.
\end{ex}

The restriction to forbidden lines from a fixed partition is essential.
In the next example one additional forbidden line prevents \SC.

\begin{ex}\label{exceptional}
On $M=\N\times\N$ take all rows and the diagonal $\Delta$ as lines.
List all requests $(S,T)$ with $S$ a finite family of rows and $T$ a
finite set of points, repeating each infinitely often. Partition the
row indices into countably many infinite sets, one for each occurrence.
From the assigned indices omit the finitely many rows in $S$ or
meeting $T$. Form a line from $T$, one diagonal point in one
remaining assigned row, and one off-diagonal point in every other
remaining assigned row. The added part is disjoint from the forbidden
rows, so the rows form an exceptional sequence. Each added line has
finite intersection with each row and with the diagonal, and two
added lines have finite intersection because their infinite parts
use disjoint rows. The repeated requests produce distinct lines,
since each has infinitely many points in its own assigned rows
and any other added line has only finitely many there. Every line
meets $\Delta$. A point off $\Delta$ therefore has no witness to
\SC\ for $S=\{\Delta\}$.
\end{ex}

Two elementary families complete the comparisons at the bottom of
the diagram.

\begin{ex}\label{weaker}
Take only the rows of $\N\times\N$ as lines. They form a special
sequence, but each point lies on just one line, so \SC\ and the pair
condition fail. In the opposite direction, take the points and lines
of the projective plane over $\Q$. Each point is an intersection of
two lines and every two distinct lines meet, so no two lines can
start a special sequence.

Finally replace every point of Example~\ref{hierarchy} for $r=1$
by two copies and include both copies in every line that contained
the original point. Intersections remain finite. Condition \SC\
pulls back from the original system, since being outside a forbidden
union is equivalent to the same condition for the original point.
The pair condition fails because every nonempty intersection contains
both copies of some point.
\end{ex}

These examples account for the strictness assertions in
Figure~\ref{fig:imp}. Example~\ref{hierarchy} separates successive
bounds and excludes \textup{(ES)} even under any fixed bound.
Example~\ref{exceptional} gives \textup{(ES)} without \SC, hence
without \RW. Example~\ref{smaller} gives both \SC\ and the pair
condition without $\mathrm{(RW)}_1$. The rows in
Example~\ref{weaker} show that \textup{(SS)} implies neither \SC\
nor \textup{(ES)}.

\bigskip

\paragraph{\bf Conflict of interest}
The author declares no conflict of interest.

\medskip

\paragraph{\bf Declaration of generative AI and AI-assisted technologies in the manuscript preparation process}
OpenAI's ChatGPT assisted with the literature search, the development
and checking of mathematical arguments and examples, and the drafting,
revision and \LaTeX{} formatting of this manuscript. The author is responsible for the final text, mathematical arguments, and bibliographic accuracy.

\medskip

\paragraph{\bf Funding}
This work was supported by the Basic Science Research Program through
the National Research Foundation of Korea (NRF), funded by the Ministry of Education (grant no.~RS-2026-25589739).

\end{document}